\documentclass[reqno]{amsart}

\usepackage[dvipsnames]{xcolor}
\usepackage{amsmath}
\usepackage{enumerate}
\usepackage{enumitem}
\usepackage{amssymb}
\usepackage{extarrows}
\usepackage{amsthm}
\usepackage{thmtools}
\usepackage{mathrsfs}
\usepackage[colorlinks, linkcolor = SeaGreen, citecolor = SeaGreen]{hyperref}
\usepackage{bm}
\usepackage{relsize}
\usepackage{esint}
\usepackage{mathabx}
\hypersetup{colorlinks = true}

\numberwithin{equation}{section}
\newtheorem{thm}{Theorem}[section]

\newtheorem{lem}[thm]{Lemma}

\newtheorem{ques}[thm]{Question}
\theoremstyle{definition}
\newtheorem{exam}[thm]{Example}
\theoremstyle{remark}

\newcommand{\D}{\mathbb D}
\newcommand{\C}{\mathbb C}

\newcommand{\ii}{\mathrm{i}}
\newcommand{\ee}{\mathrm{e}}

\newcommand{\HH}{\mathbb{H}}

\newcommand{\R}{\mathbb{R}}
\newcommand{\TT}{\mathbb{T}}

\newcommand{\T}{\TT}

\renewcommand{\index}{\operatorname{index}}
\DeclareMathOperator{\wind}{wind}

\DeclareMathOperator{\im}{Im}
\DeclareMathOperator{\re}{Re}

\DeclareMathOperator{\Log}{Log}

\title[Invertibility of Toeplitz operators on $L_a^2$ and $H^2$]
{Invertibility of Toeplitz operators on the  Bergman  and Hardy spaces}

\author[Tian]{Xianchi Tian}
\address{College of Mathematics and Statistics, Chongqing University, Chongqing, 401331, P. R. China}
\email{202306021073t@stu.cqu.edu.cn}

\author[Wang]{Jiawei Wang}
\address{School of Mathematical Sciences, Inner Mongolia University, Hohhot, 010021, P. R. China}
\email{jiaweiwang1516@163.com}

\author[Zhao]{Xianfeng Zhao}
\address{College of Mathematics and Statistics, Chongqing University, Chongqing, 401331, P. R. China}
\email{xianfengzhao@cqu.edu.cn}


\makeatletter

\newcommand{\Rmnum}[1]{\expandafter\@slowromancap\romannumeral #1@}
\@namedef{subjclassname@2020}{\textup{2020} Mathematics Subject Classification}
\makeatother
\date{\today}

\begin{document}

\begin{abstract}
In this paper, from various perspectives, we establish several sufficient conditions for Toeplitz operators with general harmonic symbols to be invertible on the Bergman space.
On the other hand, we show that there exists a bounded harmonic function $h$ such that $|h|$ is bounded below  by a positive constant on the open unit disk $\mathbb{D}$, while the corresponding Toeplitz operator is not invertible on the Bergman space. This gives a negative answer to the Douglas question on the Bergman space. Furthermore, using some properties of subharmonic functions, we prove that the Toeplitz operator with a bounded symbol
$\varphi$ on the Hardy space is invertible if the harmonic extension
$\widehat\varphi$ of $\varphi$ satisfies
$1\geqslant|\widehat\varphi(z)|\geqslant\delta>\frac{5}{6}$
for all $z\in \mathbb D$.
This means that the constant
$\sqrt{\frac{4e}{4e+1}}\approx0.957$
in  Nikol'ski\u{\i}'s earlier conjecture concerning the Douglas question
on the Hardy space is not sharp. Finally, for the Douglas question on the  Hardy space, we construct a new counterexample that is simpler and more explicit than Wolff's original example.
\end{abstract}
\maketitle
\tableofcontents

\section{Introduction}\label{S1}

Let $\D$ be the unit disk in the complex plane $\mathbb C$ and let $\partial\D$ denote the
unit circle.
The Hardy space $H^2=H^2(\partial\D)$ is the closure of the space of analytic polynomials in
$L^2(\partial\D)=L^2(\partial\D,dm)$, where $dm(e^{\ii t})=\frac{dt}{2\pi}$ is normalized arc measure.
For $\varphi\in L^\infty(\partial\D)=L^\infty(\partial\D, dm)$, the Toeplitz and Hankel operators on the Hardy space $H^2$ are defined by
\begin{align*}
\T_\varphi f=\mathbb P(\varphi f) \ \ \ \ \mathrm{and}\ \ \ \
\HH_\varphi f=(\mathbb I-\mathbb P)(\varphi f)
\end{align*}
for $f\in H^2$,
respectively,
where $\mathbb P:L^2(\partial\D)\to H^2$ is the Szeg\H{o} projection and $\mathbb I$ is the identity operator on $L^2(\partial\D)$.
For $f\in L^2(\partial\D)$, its harmonic extension (Poisson integral) is defined by
\begin{align*}
 \widehat{f}(z)
=\int_{\partial \D}\frac{1-|z|^2}{|\zeta-z|^2}f(\zeta)\,dm(\zeta),
\qquad z\in\D.
\end{align*}
If $f\in H^2$, then the harmonic extension of $f$ is analytic on $\D$ and is also denoted by $f$ for simplicity.

On the unit disk $\mathbb D$, let $dA(z)=\frac{dxdy}{\pi}$ be the normalized area measure
and write $L^2(\D)=L^2(\D,dA)$ for the space of square-integrable functions $f$ with the norm
$$
\|f\|_2=\biggl(\int_\D|f(z)|^2\,dA(z)\biggr)^{\frac{1}{2}}.
$$
The Bergman space $L_a^2$ is the closed subspace of $L^2(\D)$ consisting of analytic functions.
Therefore, $L_a^2$ is a Hilbert space with the inherited norm and inner product
$$
\langle f, g\rangle=\int_\D f(z)\overline{g(z)}\,dA(z),\ \ \ \  f, g\in L_a^2.
$$
Moreover, the Bergman space is a reproducing kernel Hilbert space and the reproducing kernel (at $z\in \mathbb D$)  is given by
$$
K_z(w)=\frac{1}{(1-\overline z w)^2}, \ \ \ \ w\in \mathbb D.
$$
In addition, the normalized reproducing kernel (at $z\in \mathbb D$)  is
$$k_z(w)=\frac{K_z(w)}{\|K_z\|_2}=\frac{1-|z|^2}{(1-\overline z w)^2}, \ \ \ \ w\in \mathbb D.$$

Let $L^\infty(\mathbb D)= L^\infty(\mathbb D, dA)$ denote the Banach algebra of essentially bounded functions on $\mathbb D$ with respect to the measure $dA$. For $\varphi \in L^\infty(\mathbb D)$, the  Toeplitz  and Hankel operators on the Bergman space $L_a^2$ are defined by
\begin{align*}
T_\varphi f=P(\varphi f) \ \ \ \ \mathrm{and}\ \ \ \ H_\varphi f=(I-P)(\varphi f)
\end{align*}
for $f\in L_a^2$, respectively,
where $P:L^2(\D)\to L_a^2$ is the  Bergman projection and $I$ stands for the identity operator on $L^2(\mathbb D)$. Using the reproducing kernel $K_z$, we can express the
orthogonal projection $P$ as the following integral operator:
$$Ph(z)=\langle Ph, K_z\rangle=\langle h, K_z\rangle=\int_{\mathbb D}\frac{h(w)}{(1-z\overline{w})^2}dA(w), \ \ \ \ h\in L^2(\mathbb D),\ \ z\in \mathbb D.$$
From the definitions of the Toeplitz and Hankel operators, we immediately obtain the following identity:
\begin{align}\label{TH}
\|\varphi f\|_2^2=\|T_\varphi f\|_2^2+\|H_\varphi f\|_2^2, \ \ \ \ f\in L_a^2.
\end{align}
For a function $\varphi$ in $L^\infty(\mathbb D)$, its Berezin transform  is defined by
$$\widetilde{\varphi}(z)=\int_{\mathbb D}\varphi(w)|k_z(w)|^2dA(w), \ \ \ \ z\in \mathbb D.$$
Usually, $\widetilde{\varphi}$ is also called the Berezin transform of the Toeplitz operator with symbol $\varphi$.

For more discussion on the Hardy space, the Bergman space, and Toeplitz and Hankel operators on these two classical function spaces, we refer the reader to \cite{Douglas}  and \cite{Zhu2007}.

A central and challenging problem in the theory of Toeplitz operators is to determine the invertibility of a given Toeplitz operator in terms of function-theoretic or geometric properties of its symbol. Although the invertibility of Toeplitz operators with general bounded
symbols on the Hardy space was completely settled  by
Devinatz \cite{Dev} in 1964, using the Riesz conjugate function theorem and the Helson--Szeg\H{o} theorem, the necessary and sufficient condition he obtained is not easy to
verify---even for symbols continuous on the unit circle.
In \cite{Douglas1}, Douglas
used a homotopy argument to prove that for a continuous function $\varphi$ on $\partial \mathbb D$, $\mathbb T_\varphi$ is invertible on the Hardy space if  $|\widehat{\varphi}|$ is bounded below  by a
positive constant $\delta$. Based on this conclusion, Douglas  posed the following question (see \cite{Douglas1}):

\begin{ques}\label{DH}
 If $\varphi\in L^\infty(\partial\mathbb{D})$ and $|\widehat{\varphi}(z)| \geqslant \delta$ for
some positive constant $\delta$ and for all $z\in \mathbb D$, then is $\mathbb T_\varphi$ invertible on the
Hardy space $H^2$?
\end{ques}

The above question has attracted considerable research interest.
Tolokonnikov \cite{Tol}  gave a positive answer to the above question under the condition that $$\frac{45}{46}<\delta \leqslant |\widehat{\varphi}(z)| \leqslant 1, \ \ \ \ z\in \mathbb D.$$
 Nikol'ski\u{\i} \cite{Nik}  improved the result of Tolokonnikov and
showed that $\mathbb T_\varphi$ is invertible provided that
 $$\frac{23}{24}<\delta\leqslant |\widehat{\varphi}(z)|\leqslant 1, \ \  \ \ z\in \mathbb D.$$
 Moreover, a slightly better estimate was established in \cite{Nik}: if
$$\sqrt{\frac{4e}{4e + 1}}< \delta< |\widehat{\varphi}(z)|\leqslant 1, \ \  \ \ z\in \mathbb D,$$
then $\mathbb T_\varphi$ is invertible on $H^2$. It is curious to note that this result of Nikol'ski\u{\i} follows also from an estimate of Hankel operators by Treil  \cite{Tre}. In a private communication in 2014,  Nikol'ski\u{\i} conjectured that the constant $\sqrt{\frac{4e}{4e + 1}}$ is sharp for the invertibility problem of $\mathbb T_\varphi$ on the Hardy space since the methods from \cite{Nik} and \cite{Tre} are quite different.
The Douglas question on the Hardy space (i.e., Question \ref{DH}) was eventually resolved by Wolff \cite{Wol}. In fact, he constructed
a bounded measurable symbol whose harmonic extension has modulus
bounded away from zero, but the corresponding  Toeplitz operator is not
invertible on the Hardy space. This gives a negative answer to Question \ref{DH} in
its general form.

Observe that the harmonic extension of a bounded function $\psi$ defined on $\partial \mathbb D$ is equal to the Berezin transform of the Toeplitz operator with symbol $\psi$ on the Hardy space.
This leads to the following natural question for Toeplitz operators on the Bergman space analogous to the Douglas question on the Hardy space:

\begin{ques}\label{DB}
Let $\varphi$ be in $L^\infty (\mathbb D)$. Then is $T_{\varphi}$ invertible on the Bergman space $L_a^2$ if $|\widetilde{\varphi}(z)| \geqslant \delta$ for a positive constant
 $\delta$
 and for all $z\in \mathbb D$?
 \end{ques}

On the one hand, a bounded function defined on the unit circle, after harmonic extension, yields a bounded harmonic function in the open unit disk; on the other hand, by Fatou's theorem (see page 5 of \cite{Dur} if needed), a bounded harmonic function on the open unit disk has radial limits almost everywhere on $\partial\mathbb D$, and its boundary function belongs to $L^\infty(\partial\mathbb D)$.
This partly explains why many properties of Toeplitz operators with harmonic symbols on the Bergman space are analogous to those of Toeplitz operators on the Hardy space $H^2$.
Consequently, in the study of the Douglas question on the Bergman space $L_a^2$, greater attention has been devoted to Toeplitz operators with bounded harmonic symbols.
Let us first review the existing results concerning the Douglas question on the Bergman space $L_a^2$ in the case of harmonic symbols.

In 1979, McDonald and Sundberg \cite{MS} showed that for a bounded real-valued harmonic function $\varphi$, the spectrum of the Toeplitz operator $T_\varphi$ is equal to the essential range of $\varphi$.  Since the Berezin transform of a bounded harmonic function is identical to the function itself, the result of \cite{MS} provides  a positive answer to the Douglas question for real-valued harmonic symbols.
In 2016,  Zhao and Zheng \cite{ZZ} proved that the Toeplitz operator $T_{\overline{z}+(az+b)}$ is invertible on $L_a^2$ if and only if $\overline{z}+(az+b)$ is invertible in $L^\infty(\mathbb D)$. Based on this conclusion, Guo, Zhao and Zheng \cite{GZZ} proved that $T_{\overline{z}+p}$ is invertible on $L_a^2$ if the infimum of $|\overline{z}+p|$ on $\mathbb{D}$ is strictly positive, where $p$ is an analytic polynomial of degree at most $2$. For an analytic polynomial $p$ with real coefficients,  Guan and Zhao \cite{GZ} proved that $T_{\overline{z}+p}$ is invertible on the Bergman space if  $\overline{z}+p$ is invertible in $L^\infty(\mathbb D)$. In 2022, Yoneda \cite{Yo} proved that
$T_{\alpha g+\beta\overline{g}}$ is invertible on $L_a^2$ if the infimum of $|\alpha g+\beta\overline{g}|$ on $\mathbb{D}$ is strictly positive,
where $\alpha, \beta\in \mathbb C$ and $g$ is bounded and analytic on $\mathbb D$.
Subsequently, Javed and Maji \cite{JM} improved Yoneda's result and proved that
$T_{\alpha g+\beta\overline {g}}$ is invertible on $L_a^2$ if and only if $\alpha g+\beta\overline {g}$ is invertible in $L^\infty(\mathbb D)$,
where $\alpha,\beta\in\C$ and
$g$ is bounded and analytic on $\mathbb D$.
In 2025, Cui, Lu, Yang and Zu \cite{CLYZ} established that the spectrum of the Toeplitz operator $T_{\overline{z}^m+(\alpha z^m+\beta)}$ is precisely the closure of the range of $\overline{z}^m+(\alpha z^m+\beta)$, where  $m$ is a positive integer  and $\alpha,\beta$ are complex constants.  Recently, Wang and Zhao \cite{WZ} showed that for any function $h$ in the disk algebra, the Toeplitz operator $T_{\overline{z}+h}$ is invertible on $L_a^2$ if $|\overline{z}+h|$ is bounded below by some positive constant on $\mathbb D$.
In summary, the results mentioned above  all provide affirmative answers to the Douglas question on the Bergman space for some special harmonic symbols.

For general harmonic symbols, Zhao and Zheng \cite{ZZ1, ZZ2} showed that $T_{\varphi}$ is invertible on the Bergman space if
$\varphi$ is a bounded harmonic function on $\mathbb D$ satisfying
$$|\varphi(z)|\geqslant \delta \|\varphi\|_\infty>\frac{2\sqrt{2}}{3}\|\varphi\|_\infty\ \ \  \ (z\in \mathbb D)$$
for some  constant $\delta$. Using techniques similar to those in \cite{ZZ1},  Yoneda \cite{Yo} employed the norm of the Bloch space to provide a sufficient condition for the invertibility of the Toeplitz operator with symbol $h+\overline{g}$ on the Bergman space, where $h$ and $g$ both belong to the Bloch space.

 If harmonic symbols are not taken into account, the answer to Question \ref{DB} is easy to obtain. In fact,  Zhao and Zheng \cite{ZZ1} proved that the answer to Question \ref{DB} is also affirmative for bounded nonnegative symbols. However, for symbols that are not nonnegative or not harmonic, the answer to the Douglas question on the Bergman space $L_a^2$ may be negative. More precisely, it was shown in \cite{ZZ1} that there is a continuous radial function $\varphi$ on the closed disk $\overline{\mathbb D}$ such that
$\varphi$ and $\widetilde{\varphi}$ are both invertible in $L^\infty (\mathbb D)$, while the Toeplitz operator $T_\varphi$ is not invertible on $L_a^2$.

In addition to the Douglas question, the invertibility problem for Toeplitz operators on the Bergman space has also been studied from various perspectives.
 In 1981, Luecking \cite{Lue} obtained several  necessary and sufficient conditions for $T_{\varphi}$ to be invertible on $L_a^2$ in the case that
$\varphi$ is nonnegative on $\mathbb D$. Using Luecking's results,  Faour \cite{Fao}  gave
a necessary condition for $T_{\varphi}$ to be  invertible if  $\varphi$ is  continuous on the closed unit disk and satisfies
$|\varphi(z_1)|\geqslant |\varphi(z_2)|$ whenever  $|z_1|\leqslant |z_2|$. In a more general setting, using the Berezin transform and atomic decomposition, Karaev \cite{Kar} obtained sufficient conditions for bounded linear operators to be invertible on the Bergman space. Applying Karaev's results, G\"{u}rdal and S\"{o}hret
\cite{Gur} established  a sufficient condition for Toeplitz operators with bounded symbols to be invertible on $L_a^2$. By means of the theory of differential equations with holomorphic coefficients, Tikaradze  \cite{Tik} characterized the invertibility of the Toeplitz operator with the symbol $\varphi(z)=az^n(z-w)^m+(\overline{z}-1/w)^m$, where $a\in\mathbb C$, $w\in\mathbb D\backslash\{0\}$, and  $m,n\in \mathbb N$. Under a certain geometric assumption, \v{C}u\v{c}kovi\'{c} and Taskinen \cite{CT} recently showed that
the Toeplitz operator $T_\varphi$ on the Bergman space is invertible if and only if the Berezin transform of $|\varphi|$ is invertible in $L^\infty(\mathbb D)$.
Moreover, they investigated the invertibility of Toeplitz operators on the Bergman space whose symbols belong to a class of general harmonic polynomials.

In Section \ref{S3} of this paper we use several different methods to study the invertibility problem for Toeplitz operators with harmonic symbols on the Bergman space, thereby providing  affirmative answers to Question \ref{DB} under certain conditions.  Specifically:
\begin{itemize}
\item Using weighted integral estimates for harmonic functions, we show that if $h$ is a bounded harmonic function satisfying
$$e^{-\frac{1}{2}}<\delta \leqslant|h(z)|\leqslant1, \ \ \ \ z\in\D,$$
then the Toeplitz operator $T_h$ is invertible on the Bergman space $L_a^2$ (see Theorem \ref{main1}). This sharpens the constant $\frac{2\sqrt{2}}{3}\thickapprox 0.94$ previously obtained in \cite{ZZ1} and \cite{ZZ2} to \(e^{-\frac{1}{2}}\thickapprox 0.6 \).\vspace{2mm}

\item For a bounded harmonic function of the form
  $$h(z)=c+\sum_{n=1}^{\infty}\alpha_n z^n+\sum_{n=1}^{\infty}\beta_n\overline z^{n},$$
we use the co-analytic coefficients of $h$to show that $T_h$ is invertible on $L_a^2$ if
$$\inf_{z\in \mathbb D}|h(z)|>\frac{1}{\sqrt{2}}\sum\limits_{n=1}^\infty|\beta_n|;$$
see Theorem \ref{main2}.\vspace{2mm}

\item Suppose that $h$ is harmonic on $\mathbb D$, continuous on the closed unit disk $\overline{\mathbb D}$, and does not vanish on $\overline{\mathbb D}$. In Theorem \ref{main3}, we compare a continuous argument $\theta$ of $h$ with the harmonic extension of $\theta|_{\partial\mathbb D}$ and obtain a sufficient condition for $T_h$ to be invertible  on the Bergman space $L_a^2$.
\vspace{2mm}

\item Let $g\in H^\infty$ (the space of bounded analytic functions on
$\mathbb D$). We show in Theorem \ref{main4} that the Toeplitz operator
$T_{\overline{z}+g}$ is invertible on $L_a^2$ provided that
 $\inf\limits_{z\in \mathbb D}|\overline{z}+g(z)|>0$. This extends the main theorem of \cite{WZ} from the requirement that \(g\) belong to the disk algebra to the setting in which \(g\) is an arbitrary bounded analytic function on \(\mathbb{D}\).
\end{itemize}

However,   in Section \ref{S4} we show  that there exists a bounded  harmonic function $h$ such that
$h$ is invertible in $L^\infty(\mathbb D)$ but the Toeplitz operator $T_h$ is not invertible
on the Bergman space. This means that the answer to the Douglas question on the Bergman space is negative for general harmonic functions.  Notably, unlike the counterexample constructed by Wolff on the Hardy space \cite{Wol}, for the Douglas question on the Bergman space, the harmonic function we construct can be expressed explicitly; see Theorem \ref{M0} for details.

 Using certain properties of subharmonic functions, we show in Section \ref{S5} that if $\varphi\in L^\infty(\partial\D)$
and there exists a constant $\delta\in (0, 1)$ such that the harmonic extension of $\varphi$ satisfies
\begin{align*}
\frac{5}{6}<\delta \leqslant |\widehat{\varphi}(z)|\leqslant 1, \ \ \  \ z\in \mathbb D,
 \end{align*}
then the Toeplitz operator $\T_\varphi $ is invertible
on the Hardy space $H^2$. This tells us that the constant
$\sqrt{\frac{4e}{4e+1}}\approx0.957$
in Nikol'ski\u{\i}'s  earlier conjecture about the Douglas question
on the Hardy space is not sharp. See Theorem \ref{main5} for the detailed discussion.
Finally, using the construction method for the counterexample to the Douglas question on the Bergman space (Theorem \ref{M0}), we construct in Theorem \ref{MH} a new counterexample to the Douglas question on the Hardy space, which has a simpler form than Wolff's original counterexample
(\cite[Theorem 6]{Wol}).

\section{Preliminaries}\label{S2}
In this section, we gather some notation and results that will be used in Sections \ref{S3} and \ref{S5}.

In what follows, for \(k=0,1,2,\cdots\), we denote by
\(C^{k}(\mathbb{D})\) the space of complex-valued functions on
\(\mathbb{D}\) all of whose partial derivatives of order at most \(k\)
exist and are continuous. We set
\[
C^{\infty}(\mathbb{D})
=\bigcap_{k=0}^{\infty}C^{k}(\mathbb{D}),
\]
the space of smooth functions on \(\mathbb{D}\), and denote by
\(C_{c}^{\infty}(\mathbb{D})\) the subspace of
\(C^{\infty}(\mathbb{D})\) consisting of functions with compact support
in \(\mathbb{D}\).

For a differentiable complex-valued function $f$, write $\partial_x f=\frac{\partial f}{\partial x}$ and $\partial_y f=\frac{\partial f}{\partial y}$, and set
\begin{align*}
\partial f=\frac{\partial f}{\partial z}=\frac{1}{2}(\partial_x f-\ii\partial_y f),\qquad
\overline\partial f=\frac{\partial f}{\partial \overline{z}}=\frac{1}{2}(\partial_x f+\ii\partial_y f).
\end{align*}
The Laplacian is
$\Delta=\partial_x^2+\partial_y^2=4\partial\overline\partial$.
Letting $\nabla f$ denote  the  gradient of $f$, we have
$$|\nabla f|^2 =|\partial_x f|^2+|\partial_y f|^2.$$

We begin with the following integral identity, which will be used in the next section.

\begin{lem}\label{NL}
Let $\Omega\subset\R^2$ be open and let $f\in C^2(\Omega)$ be real-valued and
 strictly positive. Then
\begin{align*}
\int_\Omega|\nabla\psi|^2\,dxdy
&=\int_\Omega\frac{-\Delta f}{f}|\psi|^2\,dxdy
+\int_\Omega f^2\biggl|\nabla\biggl(\frac{\psi}{f}\biggr)\biggr|^2\,dxdy
\end{align*}
 for every $\psi\in C_c^\infty(\Omega)$.
\end{lem}

\begin{proof}
First, note that
\begin{align*}
\nabla\biggl(\frac{\psi}{f}\biggr)
=\frac{\nabla\psi}{f}-\frac{\psi}{f^2}\nabla f.
\end{align*}
Since $f$ is real-valued and
$\nabla|\psi|^2=2\operatorname{Re}(\overline\psi\nabla\psi)$, a straightforward calculation gives
\begin{align}\label{pid}
\begin{split}
f^2\biggl|\nabla\biggl(\frac{\psi}{f}\biggr)\biggr|^2
&=\biggl|\nabla\psi-\frac{\psi}{f}\nabla f\biggr|^2=|\nabla\psi|^2
-\frac{2}{f}\nabla f\cdot\operatorname{Re}(\overline\psi\nabla\psi)
+\frac{|\psi|^2}{f^2}|\nabla f|^2\\
&=|\nabla\psi|^2-\frac{\nabla f}{f}\cdot\nabla|\psi|^2
+\frac{|\psi|^2}{f^2}|\nabla f|^2\\
&=|\nabla\psi|^2-\nabla f\cdot\nabla\biggl(\frac{|\psi|^2}{f}\biggr).
\end{split}
\end{align}

Let $q=\frac{|\psi|^2}{f}$.
Then $q\in C^2(\Omega)$ and
$\operatorname{supp}(q)\subset\operatorname{supp}(\psi)$, where $\operatorname{supp}(q)$ and $\operatorname{supp}(\psi)$ denote the support sets of $q$ and $\psi,$  respectively.
Choose a bounded open set $U$ with smooth boundary such that
$\operatorname{supp}(\psi)\subset U$ and $\overline U\subset\Omega$.
Thus $q$ vanishes in a neighborhood of $\partial U$, where $\partial U$ stands for the boundary of $U$. Note that
\begin{align*}
\frac{\partial}{\partial x}\biggl(q\frac{\partial f}{\partial x}\biggr)
+\frac{\partial}{\partial y}\biggl(q\frac{\partial f}{\partial y}\biggr)&=\frac{\partial q}{\partial x}\frac{\partial f}{\partial x}
+\frac{\partial q}{\partial y}\frac{\partial f}{\partial y}
+q\biggl(\frac{\partial^2 f}{\partial x^2}
+\frac{\partial^2 f}{\partial y^2}\biggr)\\
&=\nabla f\cdot\nabla q+q\Delta f.
\end{align*}
Applying Green's formula to $q\frac{\partial f}{\partial x}$ and
$q\frac{\partial f}{\partial y}$ on $U$, we obtain
\begin{align*}
\int_U\bigl(\nabla f\cdot\nabla q+q\Delta f\bigr)dxdy
&=\int_{\partial U}\Big(q\frac{\partial f}{\partial x}dy-q\frac{\partial f}{\partial y}dx\Big)=0,
\end{align*}
which gives
\begin{align*}
\int_\Omega\nabla f\cdot\nabla\biggl(\frac{|\psi|^2}{f}\biggr)\,dxdy=-\int_\Omega q\Delta f\,dxdy=-\int_\Omega\frac{\Delta f}{f}|\psi|^2\,dxdy.
\end{align*}
Integrating both sides of \eqref{pid} and applying the above identity yields
\begin{align*}
\int_\Omega f^2\biggl|\nabla\biggl(\frac{\psi}{f}\biggr)\biggr|^2\,dxdy
&=\int_\Omega|\nabla\psi|^2\,dxdy
+\int_\Omega\frac{\Delta f}{f}|\psi|^2\,dxdy.
\end{align*}
This finishes the proof.
\end{proof}

The following lemma will be used in  Sections \ref{S3} and \ref{S5} to establish sufficient conditions for the invertibility of Toeplitz operators with harmonic symbols on the Bergman space and with bounded symbols on the Hardy space, based on properties of the arguments of the respective symbols.

\begin{lem}\label{argument}
Let $U$ be an open disk and let $h$ be a complex-valued harmonic function
with no zeros on $U$. Then there exists a real-valued function  $\theta\in C^\infty(U)$ such
that $h=|h|e^{\ii\theta}$ on $U$. If $h$ extends continuously to
$\overline U$ with no zeros on $\partial U$, then $\theta$ extends
continuously to $\overline U$, and the same identity holds there.
\end{lem}

\begin{proof}
By translation and scaling, we may assume $U=\D$.
Letting $H = \frac{h}{|h|}$, then we have that $H\in C^\infty(\D)$. Moreover, for $\xi\in\{x,y\}$,
$\partial_\xi |H|^2=2\operatorname{Re}(\overline{H}\,\partial_\xi H)=0$.
Writing $A=\operatorname{Im}(\frac{\partial_x H}{H})$ and $B=\operatorname{Im}(\frac{\partial_y H}{H})$, we have that
$$
\partial_y A
= \operatorname{Im}\bigg[\frac{\partial_x\partial_y H}{H}
- \frac{(\partial_x H)(\partial_y H)}{H^2}\bigg]
= \partial_x B.$$
It follows from  Green's theorem that the integral of $A\,dx+B\,dy$ is independent of the path.
Choose $\theta_0\in\mathbb R$ with $e^{\ii\theta_0}=H(0)$ and set
$$
\theta(z) = \theta_0 + \int_{0}^z \big[\,A(x,y)\,dx+B(x,y)\,dy\big],
\qquad z\in\mathbb D .
$$
Then $\partial_x\theta=A$ and $\partial_y\theta=B$, so $\theta$ belongs to $ C^\infty(\D)$ and is real-valued.
Since $|H|=1$, we have
\begin{align*}
\begin{cases}
\operatorname{Im}(\overline H\,\partial_xH)
=\operatorname{Im}(\frac{\partial_xH}{H})
=A
=\partial_x\theta, \vspace{2mm}\\
\operatorname{Im}(\overline H\,\partial_yH)
=\operatorname{Im}(\frac{\partial_yH}{H})
=B
=\partial_y\theta.
\end{cases}
\end{align*}
Noting that $\operatorname{Re}(\overline H\,\partial_\xi H)
=\frac{1}{2}\partial_\xi |H|^2=0$, we obtain by the two identities above that
$$
\overline H\,\partial_\xi H
=\ii\operatorname{Im}(\overline H\,\partial_\xi H)
=\ii\partial_\xi\theta,
\qquad \xi\in\{x,y\}.$$
Let $F=e^{-\ii\theta}H$. Then  it follows that
\begin{align*}
  \begin{split}
    \partial_\xi F= e^{-\ii\theta}\big[\,\partial_\xi H-\ii H\,\partial_\xi\theta\,\big]= e^{-\ii\theta}\big[\,\partial_\xi H-H\overline H\,\partial_\xi H\,\big]=0,
\qquad \xi\in\{x,y\}.
  \end{split}
\end{align*}
Thus $F\equiv F(0)=1$ and $h=|h|e^{\ii\theta}$ on $\mathbb D$.

Next, we  are going to prove that $\theta$ is uniformly continuous on $\D$. If not, there exists an $\varepsilon\in (0, \pi)$ such that for any $\eta>0$, we can find $z, w\in \mathbb D$ satisfying $|z-w|<\eta$ but $|\theta(z)-\theta(w)|>\varepsilon$.
Using the  hypothesis, $H$ is uniformly continuous on $\overline{\mathbb D}$. Thus,
we can  choose a $\delta>0$ such that
$$
|H(u)-H(v)|<2\sin\Big(\frac{\varepsilon}{2}\Big)$$
for any $u,v\in\overline{\D}$ with $|u-v|<\delta.$
Since $\D$ is convex, $w+t(z-w)\in\D$ for every $t\in[0,1]$.
Thus the real-valued function
$$
g(t)=|\theta(w+t(z-w))-\theta(w)| \ \ \ \  (0\leqslant t\leqslant 1)$$
is continuous with $g(0)=0$ and
$g(1)=|\theta(z)-\theta(w)|>\varepsilon$.
By the intermediate value theorem, there exists $t_0\in(0,1]$
such that $g(t_0)=\varepsilon$. Setting $\zeta=w+t_0(z-w)$, we obtain
$$
|\theta(\zeta)-\theta(w)|=\varepsilon,\qquad
|\zeta-w|=t_0|z-w|\leqslant |z-w|<\delta.
$$
But this gives
$$
2\sin\Big(\frac{\varepsilon}{2}\Big)
=\big|e^{\ii[\theta(\zeta)-\theta(w)]}-1\big|
=|H(\zeta)-H(w)|<2\sin\Big(\frac{\varepsilon}{2}\Big),
$$
which is a contradiction.
Thus, $\theta$ is uniformly continuous on $\D$ and can be extended uniquely to a continuous function on $\overline{\D}$. Finally, the identity $h=|h|e^{\ii\theta}$ holds on $\overline{\D}$ by continuity.
\end{proof}

\begin{lem}\emph{(\cite[Lemmas~8.30--8.31]{Zhu2007})}
\label{partial}
For every $\psi\in C_c^\infty(\D)$,
\begin{align*}
\|\partial\psi\|_2=\|\overline\partial\psi\|_2.
\end{align*}
Moreover, the set $\{\partial\psi:\psi\in C_c^\infty(\D)\}$
is dense in $(L_a^2)^\perp$ with respect to the $L^2(\D)$-norm.
\end{lem}

Let $\psi\in C_c^\infty(\D)$. Then we have
\begin{align*}
4|\partial\psi|^2
&=|\partial_x \psi|^2+|\partial_y \psi|^2
  +\ii(\partial_x \psi)\overline{\partial_y \psi}-\ii(\partial_y \psi)\overline{\partial_x \psi}
\end{align*}
and
\begin{align*}
4|\overline\partial\psi|^2
&=|\partial_x \psi|^2+|\partial_y \psi|^2
  -\ii(\partial_x \psi)\overline{\partial_y \psi}+\ii(\partial_y \psi)\overline{\partial_x \psi}.
\end{align*}
Thus Lemma \ref{partial} gives
\begin{align*}
2\|\partial\psi\|_2^2
=\|\partial\psi\|_2^2+\|\overline\partial\psi\|_2^2
=\frac12\int_\D|\nabla\psi(z)|^2\,dA(z).
\end{align*}
Consequently,
\begin{align}\label{partial-norm}
\|\partial\psi\|_2^2
=\frac14\int_\D|\nabla\psi(z)|^2\,dA(z),
\qquad\psi\in C_c^\infty(\D).
\end{align}

The next lemma gives the essential spectrum and Fredholm index of Toeplitz operators  with continuous symbols on the Bergman space.

\begin{lem}\emph{(\cite[Theorems 19 and 24]{Str})}\label{Toeplitz F index}
For $\phi\in C(\overline\D)$, the essential spectrum of the Toeplitz operator $T_\phi$
is given by
\begin{align*}
\sigma_{\ee}(T_\phi)=\{\lambda\in\C:T_\phi-\lambda I\text{ is not a Fredholm  operator}\}=\phi(\partial\D).
\end{align*}
If $T_\phi$ is a Fredholm operator, then the Fredholm index of $T_{\phi}$ is given by
\begin{align*}
\operatorname{index}(T_\phi)=\dim\ker (T_\phi)-\dim\ker (T_\phi^*)=-\operatorname{wind}(\phi(\partial\D),0),
\end{align*}
where $\operatorname{wind}(\phi(\partial\D),0)$ is the winding number of the closed oriented curve $\phi(\partial\D)$ with respect to the origin.
\end{lem}

Recall that a function $u:\Omega\to[-\infty,\infty)$ on an open set $\Omega\subset\mathbb{C}$ is subharmonic if it is upper semicontinuous and satisfies the submean inequality
$$
u(z_0)\leqslant \frac{1}{2\pi}\int_0^{2\pi}u(z_0+re^{i\theta})\,d\theta
$$
for every $z_0\in\Omega$ and every $r>0$ with $\overline{D(z_0,r)}\subset\Omega$. Here, $\overline{D(z_0,r)}$ denotes the closure of the disk $D(z_0, r)=\{z\in \mathbb C: |z-z_0|<r\}$.
See Chapter I, Section 6 of \cite{Gar} for more details concerning subharmonic functions.

We conclude this section with a removable singularity
theorem for subharmonic functions, which will be used to obtain
a sufficient condition for the invertibility of Toeplitz operators on the Hardy space $H^2$.

\begin{lem}\emph{(\cite[Theorem~3.6.1]{Ran})} \label{polar}
Let $U$ be an open subset of $\mathbb{C}$. Recall that a set $E\subset\mathbb{C}$ is called \emph{polar} if there exists a subharmonic function $v$ on $\mathbb{C}$, not identically $-\infty$, such that
$
E \subset \{z\in\mathbb{C}: v(z)=-\infty\}.
$
Let $E$ be a relatively closed polar subset of $U$, and let $u$ be a subharmonic function on $U\backslash E$. If $u$ is locally bounded above across $E$ (i.e., each point of $E$ has a neighborhood $N$ such that $u$ is bounded above on $N\backslash E$), then $u$ has a subharmonic extension to the whole of $U$.
\end{lem}

\section{Invertibility of Toeplitz operators on the  Bergman space}\label{S3}

This section is devoted to establishing four sufficient conditions for Toeplitz
operators with bounded harmonic symbols to be invertible on the Bergman space $L_a^2$.

\subsection{Invertibility via weighted integral estimates for harmonic functions}\mbox{}

In this subsection, for Toeplitz operators with harmonic symbols on the Bergman space, we establish a result analogous to the Tolokonnikov and Nikol'ski\u{\i} conditions on the Hardy space.  The main theorem of this subsection is as follows. The idea for obtaining this sufficient condition is derived from Luecking's estimation method for Hankel operators on the Bergman space (see Section 8.6 of \cite{Zhu2007}).
\begin{thm}\label{main1}
Let $h\in L^\infty(\D)$ be complex-valued and harmonic on $\D$.
Suppose that there is a constant  $\delta$ such that
\begin{align*}
e^{-\frac12}<\delta \leqslant|h(z)|\leqslant1, \ \ \ \ z\in\D.
\end{align*}
Then $T_h$ is invertible on $L_a^2$ and
\begin{align*}
\|T_h^{-1}\|\leqslant\frac{1}{\delta\sqrt{(1-s)e^s}},
\end{align*}
where $s=\sqrt{-2\log\delta}$.
\end{thm}

Before presenting the details of the proof of Theorem \ref{main1}, we briefly outline the idea of the proof.  The idea of the proof is based on the following identity:
\begin{align*}
\|T_hf\|_2^2=\|hf\|_2^2-\|H_hf\|_2^2,
\qquad f\in L_a^2.
\end{align*}
Since $|h|\geqslant\delta>0$, it is natural to ask whether there
exists a positive constant $c<1$ such that
$\|H_hf\|_2\leqslant c\|hf\|_2$.
To do so, we use integration by parts to reduce the problem to
a weighted integral estimate involving
$\big|\frac{\overline\partial h}{h}\big|^2$.
Applying the same argument to $\overline h$ leads to an estimate
involving $\big|\frac{\partial h}{h}\big|^2$.
Since both quantities are closely related to the derivatives of
$\log|h|$, we need to construct a suitable weight in terms of
$u=\log\big(\frac{|h|}{\delta}\big)$.
Combining the harmonicity of $h$ with the assumption $\delta>e^{-\frac{1}{2}}$ yields the desired estimates simultaneously. Therefore, $T_h$ and $T_{\overline{h}}$ are both bounded below on the Bergman space $L_a^2$, which yields that $T_h$ is invertible on $L_a^2$.

Let us first estimate the norms of the Toeplitz and Hankel operators with symbols bounded below.

\begin{lem}\label{norms estimates}
Suppose that $g\in C^1(\D)\cap L^\infty(\D)$ and
$\inf\limits_{z\in\D}|g(z)|>0$.
If there is a number $\kappa\in(0,1]$ such that
\begin{align*}
\int_\D\frac{|(\overline\partial g)(z)|^2}{|g(z)|^2}|\psi(z)|^2\,dA(z)
\leqslant(1-\kappa)\|\partial\psi\|_2^2,
\qquad \psi\in C_c^\infty(\D),
\end{align*}
then
\begin{align*}
\|H_gf\|_2^2\leqslant(1-\kappa)\|gf\|_2^2\qquad\text{and}\qquad
\|T_gf\|_2^2\geqslant\kappa\|gf\|_2^2,
\qquad f\in L_a^2.
\end{align*}
\end{lem}

\begin{proof}
Fix $f\in L_a^2$ and write $\mathcal M=(L_a^2)^\perp$.
By Lemma \ref{partial}, every $\partial\psi$ with
$\psi\in C_c^\infty(\D)$ belongs to $\mathcal M$, and these
functions form a dense subspace of $\mathcal M$.
Since $gf=P(gf)+H_gf$ and $P(gf)\in L_a^2$, we have that
\begin{align*}
\langle gf,\partial\psi\rangle=\langle P(gf),\partial\psi\rangle
  +\langle H_gf,\partial\psi\rangle=\langle H_gf,\partial\psi\rangle.
\end{align*}
We claim that
\begin{align}\label{norm Hg}
\|H_gf\|_2
=\sup_{\substack{\psi\in C_c^\infty(\D)\\
                  \|\partial\psi\|_2\leqslant1}}
  |\langle gf,\partial\psi\rangle|.
\end{align}
Indeed, by the Cauchy--Schwarz  inequality, we have
\begin{align*}
|\langle gf,\partial\psi\rangle|
=|\langle H_gf,\partial\psi\rangle|
\leqslant\|H_gf\|_2\|\partial\psi\|_2
\leqslant\|H_gf\|_2
\end{align*}
when $\|\partial\psi\|_2\leqslant1$.
It follows that
$$\sup_{\substack{\psi\in C_c^\infty(\D)\\
                  \|\partial\psi\|_2\leqslant1}}|\langle gf,\partial\psi\rangle| \leqslant \|H_gf\|_2.$$
If $H_gf=0$, then the desired result follows immediately.
Otherwise, we set $v=\frac{H_gf}{\|H_gf\|_2}$.
Then $v\in\mathcal M$ and $\|v\|_2=1$.
By Lemma~\ref{partial}, there is a sequence
$\{\psi_j\}_{j=1}^\infty\subset C_c^\infty(\D)$ such that $\partial\psi_j\rightarrow v$  in $L^2(\D)$ as $j\rightarrow \infty$. Moreover, we have
$$
\|\partial\psi_j\|_2
\leqslant \|v\|_2+\|\partial\psi_j-v\|_2
=1+\|\partial\psi_j-v\|_2.$$
Define
\begin{align*}
a_j=\max\{1,\|\partial\psi_j\|_2\} \ \ \ \ \mathrm{and}\ \ \ \
\eta_j=\frac{\psi_j}{a_j}, \ \ j=1, 2, \cdots.
\end{align*}
Then we have $\lim\limits_{j\to\infty}a_j=1$, $\eta_j\in C_c^\infty(\D)$ and
$\|\partial\eta_j\|_2\leqslant1$ for all $j\geqslant 1$.
Moreover,
\begin{align*}
\|\partial\eta_j-v\|_2
&\leqslant\frac{1}{a_j}\|\partial\psi_j-v\|_2
  +\Bigl|\frac{1}{a_j}-1\Bigr|\|v\|_2\to 0\qquad (j\to \infty).
\end{align*}
Consequently,
\begin{align*}
\lim_{j\to\infty}|\langle gf,\partial\eta_j\rangle|=\lim_{j\to\infty}|\langle H_gf,\partial\eta_j\rangle|=|\langle H_gf,v\rangle|=\Big|\Big\langle H_gf, \frac{H_gf}{\|H_gf\|_2}\Big\rangle\Big|=\|H_gf\|_2.
\end{align*}
This proves  \eqref{norm Hg}.

To complete the proof of the lemma, we first
fix $\psi\in C_c^\infty(\D)$ and
note that
\begin{align*}
\overline{\partial\psi}
&=\frac{1}{2}\overline{(\partial_x\psi-\ii\partial_y\psi)}
=\frac{1}{2}\bigl(\overline{\partial_x\psi}+\ii\overline{\partial_y\psi}\bigr)=\frac{1}{2}\bigl(\partial_x\overline\psi+\ii\partial_y\overline\psi\bigr)
=\overline\partial \, (\overline\psi).
\end{align*}
This gives
\begin{align*}
\langle gf,\partial\psi\rangle
&=\int_\D g(z)f(z)\overline{(\partial\psi)(z)}\,dA(z)\\
&=\frac12\int_\D g(z)f(z)(\partial_x\overline\psi)(z)\,dA(z)+\frac{\ii}{2}\int_\D g(z)f(z)(\partial_y\overline\psi)(z)\,dA(z).
\end{align*}
Define a function $F$ on $\R^2$ by
\begin{align*}
F(x,y)=
\begin{cases}
g(x+\ii y)f(x+\ii y)\overline{\psi(x+\ii y)},
   &x^2+y^2<1,\vspace{2mm}\\
0,&x^2+y^2\geqslant1.
\end{cases}
\end{align*}
 Then $\operatorname{supp}(\psi)$ is compact and contained in $\D$. Since $gf\in C^1(\D)$, $F\in C^1(\R^2)$ and
\begin{align*}
\operatorname{supp}(F)\cup\operatorname{supp}(\partial_x F)\cup\operatorname{supp}(\partial_y F)
\subset\operatorname{supp}(\psi).
\end{align*}
Hence, $\partial_x F,\partial_y F\in L^1(\R^2, dA)$.

Using Fubini's theorem and the fundamental theorem of calculus, we have
\begin{align*}
&\int_\D\bigl[(\partial_x(gf))(z)\overline{\psi(z)}
                    +g(z)f(z)(\partial_x\overline\psi)(z)\bigr]\,dA(z)\\
&=\frac1\pi\int_{-1}^{1}\int_{-1}^{1}
       (\partial_x F)(x,y)\,dxdy\\
&=\frac1\pi\int_{-1}^{1}\bigl[F(1,y)-F(-1,y)\bigr]dy=0,
\end{align*}
where the last equality is due to $F(1,y)=F(-1,y)=0$.
Similarly,
\begin{align*}
&\int_\D\bigl[(\partial_y(gf))(z)\overline{\psi(z)}+g(z)f(z)(\partial_y\overline\psi)(z)\bigr]\,dA(z)=0.
\end{align*}
It follows that
\begin{align*}
\int_\D g(z)f(z)(\partial_x\overline\psi)(z)\,dA(z)
&=-\int_\D(\partial_x(gf))(z)\overline{\psi(z)}\,dA(z)
\end{align*}
and
\begin{align*}
\int_\D g(z)f(z)(\partial_y\overline\psi)(z)\,dA(z)
&=-\int_\D(\partial_y(gf))(z)\overline{\psi(z)}\,dA(z).
\end{align*}
Therefore, we obtain
\begin{align*}
\langle gf,\partial\psi\rangle
&=\frac12\int_\D g(z)f(z)(\partial_x\overline\psi)(z)\,dA(z)+\frac{\ii}{2}\int_\D g(z)f(z)(\partial_y\overline\psi)(z)\,dA(z)\\
&=-\frac12\int_\D(\partial_x(gf))(z)\overline{\psi(z)}\,dA(z)-\frac{\ii}{2}\int_\D(\partial_y(gf))(z)\overline{\psi(z)}\,dA(z)\\
&=-\int_\D\frac12\bigl[(\partial_x(gf))(z)+\ii(\partial_y(gf))(z)\bigr]\overline{\psi(z)}\,dA(z)\\
&=-\int_\D(\overline\partial(gf))(z)\overline{\psi(z)}\,dA(z).
\end{align*}
Since $\overline\partial(gf)=(\overline\partial g)f+g\overline\partial f$ and  $\overline\partial f=0$, we have
\begin{align*}
\langle gf,\partial\psi\rangle
=-\int_\D(\overline\partial g)(z)f(z)\overline{\psi(z)}\,dA(z),
\qquad\psi\in C_c^\infty(\D).
\end{align*}
By the assumption, $g$ has no zeros. Thus we may write $(\overline\partial g)f=(gf)\frac{\overline\partial g}{g}$.
Note that $\frac{\overline{\partial}g}{g}\overline{\psi}$ has compact support and belongs to $L^2(\D)$.
Using the  Cauchy--Schwarz inequality gives
\begin{align*}
|\langle gf,\partial\psi\rangle|
&=\Biggl|\int_\D g(z)f(z)\frac{(\overline\partial g)(z)}{g(z)}
                       \overline{\psi(z)}\,dA(z)\Biggr|\\
&\leqslant\int_\D |g(z)f(z)|\frac{|(\overline\partial g)(z)|}{|g(z)|}|\psi(z)|\,dA(z)\\
&\leqslant\Biggl(\int_\D|g(z)f(z)|^2\,dA(z)\Biggr)^{\frac12}
  \Biggl(\int_\D\frac{|(\overline\partial g)(z)|^2}{|g(z)|^2}|\psi(z)|^2\,dA(z)
  \Biggr)^{\frac12}\\
&\leqslant\sqrt{1-\kappa}\,\|gf\|_2\|\partial\psi\|_2,
\end{align*}
where the last inequality follows from the assumption.
Taking the supremum over
$\psi\in C_c^\infty(\D)$ with $\|\partial\psi\|_2\leqslant1$
and using \eqref{norm Hg}, we have
\begin{align*}
\|H_gf\|_2\leqslant\sqrt{1-\kappa}\,\|gf\|_2.
\end{align*}
Finally, \eqref{TH} yields
\begin{align*}
\|T_gf\|_2^2
&=\|gf\|_2^2-\|H_gf\|_2^2\geqslant\|gf\|_2^2-(1-\kappa)\|gf\|_2^2
=\kappa\|gf\|_2^2,
\end{align*}
as desired.
\end{proof}

Before proceeding to the proof of Theorem \ref{main1}, we require one more key lemma.

\begin{lem}\label{mfM}
Let $f\in C^2(\D)$ be real-valued and let $m,M$ be real constants such that
\begin{align*}
0<m\leqslant f(z)\leqslant M<\infty,\qquad z\in\D.
\end{align*}
If $g:\D\to[0,\infty)$ is continuous and
\begin{align*}
-(\Delta f)(z)\geqslant 4f(z)g(z),\qquad z\in\D,
\end{align*}
then
\begin{align*}
\int_\D g(z)|\psi(z)|^2\,dA(z)
\leqslant\Bigl(1-\frac{m}{M}\Bigr)\|\partial\psi\|_2^2,
\qquad\psi\in C_c^\infty(\D).
\end{align*}
\end{lem}

\begin{proof}
Let $\psi\in C_c^\infty(\D)$. Clearly,  we
 may  assume that $\psi$ is nonzero.
For $c\in(0,m)$, set $f_c=f-c$.
Then
$f_c\in C^2(\D)$ and
\begin{align*}
0<m-c\leqslant f_c(z)\leqslant M-c,\qquad z\in\D.
\end{align*}
Moreover, $(\Delta f_c)(z)=(\Delta f)(z).$
The hypothesis of the lemma now gives
\begin{align*}
-(\Delta f_c)(z)=-(\Delta f)(z)
\geqslant4f(z)g(z)\geqslant0,\qquad z\in\D.
\end{align*}
Since $f_c(z)>0$, it follows that
\begin{align*}
\frac{-(\Delta f_c)(z)}{4f_c(z)}\geqslant0,
\qquad z\in\D.
\end{align*}
By $0<m\leqslant f(z)\leqslant M$ and $c>0$, we deduce that
\begin{align*}
0<1-\frac{c}{m}
\leqslant1-\frac{c}{f(z)}
\leqslant1-\frac{c}{M}<1,  \ \ \ \ z\in \mathbb D.
\end{align*}
From the above inequalities, we have
\begin{align}\label{eg}
\begin{split}
0&\leqslant g(z)
\leqslant\frac{-(\Delta f)(z)}{4f(z)}=\frac{f_c(z)}{f(z)}
   \bigg[\frac{-(\Delta f_c)(z)}{4f_c(z)}\bigg]\\
&=\Bigl(1-\frac{c}{f(z)}\Bigr)
   \bigg[\frac{-(\Delta f_c)(z)}{4f_c(z)}\bigg]\\
   &\leqslant\Bigl(1-\frac{c}{M}\Bigr)
   \bigg[\frac{-(\Delta f_c)(z)}{4f_c(z)}\bigg],\qquad z\in\D.
   \end{split}
\end{align}

Denoting $K=\operatorname{supp}(\psi)$, we have
\begin{align*}
\operatorname{supp}(\nabla\psi)
\cup\operatorname{supp}\biggl(\frac{\psi}{f_c}\biggr)
\cup\operatorname{supp}\biggl(\nabla\biggl(\frac{\psi}{f_c}\biggr)\biggr)
\subset K.
\end{align*}
Note that the functions $g$, $f_c$ and $\Delta f_c$ are continuous on
$\D$, and
\begin{align*}
\frac{1}{f_c(z)}\leqslant\frac{1}{m-c},
\qquad z\in \D.
\end{align*}
Then it follows from  Lemma \ref{NL} that
\begin{align*}
\frac14\int_\D|\nabla\psi(z)|^2\,dA(z)
&=\int_\D\frac{-(\Delta f_c)(z)}{4f_c(z)}
                  |\psi(z)|^2\,dA(z)+\frac14\int_\D [f_c(z)]^2
       \biggl|\nabla\biggl(\frac{\psi}{f_c}\biggr)(z)\biggr|^2\,dA(z).
\end{align*}
Since the last integral is nonnegative, we conclude by (\ref{partial-norm}) that
\begin{align*}
\int_\D\frac{-(\Delta f_c)(z)}{4f_c(z)}|\psi(z)|^2\,dA(z)
&\leqslant\frac14\int_\D|\nabla\psi(z)|^2\,dA(z)=\|\partial\psi\|_2^2.
\end{align*}
It follows from (\ref{eg}) and the above estimate that
\begin{align}\label{c/M}
\begin{split}
\int_\D g(z)|\psi(z)|^2\,dA(z)
&\leqslant\int_\D\Bigl(1-\frac{c}{M}\Bigr)
       \bigg[\frac{-(\Delta f_c)(z)}{4f_c(z)}\bigg]|\psi(z)|^2\,dA(z)\\
&=\Bigl(1-\frac{c}{M}\Bigr)
       \int_\D\frac{-(\Delta f_c)(z)}{4f_c(z)}|\psi(z)|^2\,dA(z)\\
&\leqslant\Bigl(1-\frac{c}{M}\Bigr)\|\partial\psi\|_2^2,\ \ \ \ c\in (0, m).
\end{split}
\end{align}

Finally, for every integer $n\geqslant1$, define
\begin{align*}
c_n=\frac{mn}{n+1}.
\end{align*}
Then $0<c_n<m$ and
\begin{align*}
1-\frac{c_n}{M}=1-\frac{m}{M}+\frac{m}{M(n+1)}.
\end{align*}
Applying (\ref{c/M}) with $c=c_n$, we have
\begin{align*}
\int_\D g(z)|\psi(z)|^2\,dA(z)
\leqslant\Bigl(1-\frac{m}{M}+\frac{m}{M(n+1)}\Bigr)
             \|\partial\psi\|_2^2,
\qquad n\geqslant1.
\end{align*}
Letting  $n\to\infty$ yields
\begin{align*}
\int_\D g(z)|\psi(z)|^2\,dA(z)\leqslant\Bigl(1-\frac{m}{M}\Bigr)\|\partial\psi\|_2^2.
\end{align*}
This finishes the proof of the lemma.
\end{proof}

Now we are in a position to prove Theorem \ref{main1}.

\begin{proof}[Proof of Theorem \ref{main1}]
Since $h$ is harmonic on $\D$, it belongs to $C^\infty(\D)$.
The lower bound $|h(z)|\geqslant\delta>0$ ensures that $h$ has no zeros there.
Moreover, $e^{-\frac{1}{2}}<\delta\leqslant1$ gives
\begin{align*}
-\frac{1}{2}<\log\delta\leqslant 0 \ \ \ \ \mathrm{and} \ \ \ \
0\leqslant s=\sqrt{-2\log\delta}<1.
\end{align*}
Let
\begin{align*}
u(z)=\log\Big(\frac{|h(z)|}{\delta}\Big)
=\frac{1}{2}\log\bigl[h(z)\overline{h(z)}\bigr]-\log\delta,
\qquad z\in\D.
\end{align*}
Then  we obtain $u\in C^\infty(\D)$.
Since
$$
1\leqslant\frac{|h(z)|}{\delta}\leqslant\frac1\delta,
$$
we have
$$0\leqslant u(z)\leqslant-\log\delta=\frac{s^2}{2}.$$

Next we compute  $|\nabla u|^2$ and $\Delta u$. Using
\begin{align*}
(\partial\overline h)(z)=\overline{(\overline\partial h)}(z),
\end{align*}
 we obtain
\begin{align*}
(\partial u)(z)=\frac{(\partial h)(z)\overline{h(z)}
             +h(z)(\partial\overline h)(z)}{2h(z)\overline{h(z)}}=\frac12\bigg(\frac{(\partial h)(z)}{h(z)}
             +\frac{\overline{(\overline\partial h)(z)}}{\overline{h(z)}}\bigg):=\frac{a(z)+b(z)}{2},
\end{align*}
where
\begin{align*}
a(z)=\frac{(\partial h)(z)}{h(z)},\qquad
b(z)=\overline{\bigg[\frac{(\overline\partial h)(z)}{h(z)}\bigg]},
\qquad z\in\D.
\end{align*}
Note that $a$ and $b$ are smooth on $\D$.
Since $u$ is real-valued,  both $(\partial_x u)(z)$ and $(\partial_y u)(z)$
are real-valued. Therefore,
\begin{align}\label{nabu}
\begin{split}
|\nabla u(z)|^2&=[(\partial_x u)(z)]^2+[(\partial_y u)(z)]^2=\bigl|(\partial_x u)(z)-\ii(\partial_y u)(z)\bigr|^2\\
&=4|(\partial u)(z)|^2=|a(z)+b(z)|^2.
\end{split}
\end{align}

Next, we are going to calculate $\Delta u$.  Since $h$ is harmonic on $\mathbb D$,
\begin{align*}
\overline\partial\partial h=\partial\overline\partial h
=\frac14\Delta h=0.
\end{align*}
Thus, we have
\begin{align*}
(\overline\partial a)(z)
=\frac{h(z)(\overline\partial\partial h)(z)
              -(\partial h)(z)(\overline\partial h)(z)}{h^2(z)}=-\frac{(\partial h)(z)(\overline\partial h)(z)}{h^2(z)}
=-a(z)\overline{b(z)},
\end{align*}
and similarly
\begin{align*}
(\overline\partial b)(z)=-\overline{a(z)}b(z).
\end{align*}
Using $\partial u=\frac{a+b}{2}$, we obtain
\begin{align}\label{lapu}
\begin{split}
(\Delta u)(z)&=4(\overline \partial \partial u)(z)= 2\bigl[(\overline\partial a)(z)+(\overline\partial b)(z)\bigr]\\
&=-2\bigl[a(z)\overline{b(z)}+\overline{a(z)}b(z)\bigr]=-4\operatorname{Re}\bigl[a(z)\overline{b(z)}\bigr].
\end{split}
\end{align}

Fix $\varepsilon\in(0,1-s^2)$ and let
\begin{align*}
q_\varepsilon(z)=\sqrt{\varepsilon+2u(z)},\ \qquad
f_\varepsilon(z)=\big[1-q_\varepsilon(z)\big]e^{q_\varepsilon(z)},
\quad z\in\D.
\end{align*}
Then $q_\varepsilon$ and $f_\varepsilon$ belong to
$C^\infty(\D)$. Moreover,
\begin{align*}
0<\sqrt\varepsilon\leqslant q_\varepsilon(z)
\leqslant \sqrt{\varepsilon+s^2}<1,\qquad z\in\D,
\end{align*}
since  $0\leqslant2u(z)\leqslant s^2$.
Observe that the function $t\mapsto(1-t)e^t$ is decreasing on $[0,1)$ and has value $1$
at $t=0$. So, we have
\begin{align}\label{epsilon}
0<\bigl(1-\sqrt{\varepsilon+s^2}\bigr)e^{\sqrt{\varepsilon+s^2}}
\leqslant f_\varepsilon(z)\leqslant1,
\qquad z\in\D.
\end{align}
 For $\xi\in\{x,y\}$, differentiating
$q_\varepsilon^2(z)=\varepsilon+2u(z)$ gives
\begin{align*}
2q_\varepsilon(z)(\partial_\xi q_\varepsilon)(z)
=2(\partial_\xi u)(z),
\end{align*}
to get that
\begin{align*}
(\partial_\xi q_\varepsilon)(z)
=\frac{(\partial_\xi u)(z)}{q_\varepsilon(z)},
\end{align*}
since $q_\varepsilon(z)>0$.
It follows that
\begin{align*}
(\partial_\xi f_\varepsilon)(z)
&=-(\partial_\xi q_\varepsilon)(z)e^{q_\varepsilon(z)}+(1-q_\varepsilon(z))e^{q_\varepsilon(z)}
                    (\partial_\xi q_\varepsilon)(z)\\
                    &=-q_\varepsilon(z)e^{q_\varepsilon(z)}
                    (\partial_\xi q_\varepsilon)(z)=-e^{q_\varepsilon(z)}(\partial_\xi u)(z).
\end{align*}
Furthermore,
\begin{align*}
(\partial_\xi^2 f_\varepsilon)(z)
&=-e^{q_\varepsilon(z)}(\partial_\xi q_\varepsilon)(z)
                         (\partial_\xi u)(z)
  -e^{q_\varepsilon(z)}(\partial_\xi^2 u)(z)\\
&=-\frac{e^{q_\varepsilon(z)}}{q_\varepsilon(z)}
                         [(\partial_\xi u)^2(z)]
  -e^{q_\varepsilon(z)}(\partial_\xi^2 u)(z).
\end{align*}
Adding the identities for $\xi=x$ and $\xi=y$, we conclude that
\begin{align*}
(\Delta f_\varepsilon)(z)
&=-\frac{e^{q_\varepsilon(z)}}{q_\varepsilon(z)}
       \bigl[(\partial_x u)^2(z)+(\partial_y u)^2(z)\bigr]\\
&\quad-e^{q_\varepsilon(z)}
       \bigl[(\partial^2_x u)(z)+(\partial_y^2 u)(z)\bigr]\\
&=-\frac{e^{q_\varepsilon(z)}}{q_\varepsilon(z)}|\nabla u(z)|^2
       -e^{q_\varepsilon(z)}(\Delta u)(z).
\end{align*}
Substituting (\ref{nabu}) and
\eqref{lapu} into the above equation, we obtain
\begin{align*}
-\frac14(\Delta f_\varepsilon)(z)
&=\frac{e^{q_\varepsilon(z)}}{4q_\varepsilon(z)}|a(z)+b(z)|^2
       -e^{q_\varepsilon(z)}\operatorname{Re}\bigl(a(z)\overline{b(z)}\bigr)\\
&=\frac{e^{q_\varepsilon(z)}}{4q_\varepsilon(z)}
  \bigl[|a(z)+b(z)|^2
       -4q_\varepsilon(z)\operatorname{Re}\bigl(a(z)\overline{b(z)}\bigr)\bigr],
\end{align*}
where
\begin{align*}
&|a(z)+b(z)|^2
       -4q_\varepsilon(z)\operatorname{Re}\bigl(a(z)\overline{b(z)}\bigr)\\
&\quad=|a(z)|^2+|b(z)|^2
       +2(1-2q_\varepsilon(z))\operatorname{Re}\bigl(a(z)\overline{b(z)}\bigr)\\
&\quad=\bigl|a(z)+(1-2q_\varepsilon(z))b(z)\bigr|^2
       +\bigl(1-(1-2q_\varepsilon(z))^2\bigr)|b(z)|^2\\
&\quad=\bigl|a(z)+(1-2q_\varepsilon(z))b(z)\bigr|^2
       +4q_\varepsilon(z)(1-q_\varepsilon(z))|b(z)|^2.
\end{align*}
Since $f_\varepsilon=(1-q_\varepsilon)e^{q_\varepsilon}$ and $q_\varepsilon(z)>0$, we find  that
\begin{align*}
-\frac{1}{4}(\Delta f_\varepsilon)(z)
&=\frac{e^{q_\varepsilon(z)}}{4q_\varepsilon(z)}
       \bigl|a(z)+(1-2q_\varepsilon(z))b(z)\bigr|^2+f_\varepsilon(z)|b(z)|^2
\geqslant f_\varepsilon(z)|b(z)|^2.
\end{align*}
Then interchanging $a$ and $b$ in the same calculation gives
\begin{align*}
&|a(z)+b(z)|^2
-4q_\varepsilon(z)\operatorname{Re}
\bigl(a(z)\overline{b(z)}\bigr)=
\bigl|b(z)+(1-2q_\varepsilon(z))a(z)\bigr|^2
+4q_\varepsilon(z)(1-q_\varepsilon(z))|a(z)|^2.
\end{align*}
Consequently,
\begin{align*}
-\frac14(\Delta f_\varepsilon)(z)
&=\frac{e^{q_\varepsilon(z)}}{4q_\varepsilon(z)}
\bigl|b(z)+(1-2q_\varepsilon(z))a(z)\bigr|^2
+f_\varepsilon(z)|a(z)|^2\geqslant f_\varepsilon(z)|a(z)|^2.
\end{align*}

Define  two nonnegative continuous functions by
\begin{align*}
h_1(z)=|b(z)|^2=\frac{|(\overline\partial h)(z)|^2}{|h(z)|^2}\quad \text{and} \quad
h_2(z)=|a(z)|^2=\frac{|(\partial h)(z)|^2}{|h(z)|^2},
\qquad z\in\D.
\end{align*}
Using the above  two estimates, we obtain
\begin{align*}
-(\Delta f_\varepsilon)(z)
\geqslant4f_\varepsilon(z)h_j(z)\geqslant0,
\qquad z\in\D,\quad j=1,2.
\end{align*}
By (\ref{epsilon}), $f_\varepsilon$ is bounded below by
a positive constant and above by $1$. Applying Lemma \ref{mfM}
to $f_{\varepsilon}$ and $h_j$ for $j=1,2$, we obtain
\begin{align}\label{hj}
\begin{split}
\int_\D h_j(z)|\psi(z)|^2\,dA(z)\leqslant\Bigl[1-\bigl(1-\sqrt{\varepsilon+s^2}\bigr)
e^{\sqrt{\varepsilon+s^2}}\Bigr]\|\partial\psi\|_2^2,\ \ \ \ \psi\in C_c^\infty(\D).
\end{split}
\end{align}
For $j=1$, the estimate in  (\ref{hj}) allows us to apply Lemma \ref{norms estimates} to $h$. Thus, we conclude that
\begin{align*}
\|T_hg\|_2^2\geqslant\bigl(1-\sqrt{\varepsilon+s^2}\bigr)e^{\sqrt{\varepsilon+s^2}}\|hg\|_2^2,
\qquad g\in L_a^2.
\end{align*}
For the harmonic function $\overline{h}$, we have
\begin{align*}
\frac{|(\overline\partial\overline h)(z)|^2}{|\overline h(z)|^2}
=\frac{|\overline{(\partial h)(z)}|^2}{|h(z)|^2}
=\frac{|(\partial h)(z)|^2}{|h(z)|^2}=h_2(z).
\end{align*}
So, using (\ref{hj}) with $j=2$ gives the corresponding estimate  for $\overline h$:
\begin{align*}
\|T_{\overline h}g\|_2^2\geqslant\bigl(1-\sqrt{\varepsilon+s^2}\bigr)e^{\sqrt{\varepsilon+s^2}}\|\overline h g\|_2^2=\bigl(1-\sqrt{\varepsilon+s^2}\bigr)e^{\sqrt{\varepsilon+s^2}}\|hg\|_2^2,
\qquad g\in L_a^2.
\end{align*}
As a result, we obtain
\begin{align*}
\begin{cases}
\|T_hg\|_2^2
\geqslant\bigl(1-\sqrt{\varepsilon+s^2}\bigr)
e^{\sqrt{\varepsilon+s^2}}\|hg\|_2^2, \vspace{2mm}\\
\|T_{\overline h}g\|_2^2
\geqslant\bigl(1-\sqrt{\varepsilon+s^2}\bigr)
e^{\sqrt{\varepsilon+s^2}}\|hg\|_2^2.
\end{cases}
\end{align*}
Since $|h(z)|\geqslant\delta>0$ on $\D$, we have
$\|hg\|_2\geqslant\delta\|g\|_2$ for every $g\in L_a^2$.
Thus, both $T_h$ and $T_{h}^*=T_{\overline h}$ are bounded below on $L_a^2$. This implies that  $T_h$ is invertible on $L_a^2$ and
\begin{align*}
\|T_h^{-1}\|
\leqslant\frac{1}{\delta\sqrt{
\bigl(1-\sqrt{\varepsilon+s^2}\bigr)e^{\sqrt{\varepsilon+s^2}}}}.
\end{align*}
Since $\varepsilon\in(0,1-s^2)$ is arbitrary, we finally obtain that
\begin{align*}
\|T_h^{-1}\|\leqslant\frac{1}{\delta\sqrt{(1-s)e^s}}.
\end{align*}
This completes the proof of Theorem \ref{main1}.
\end{proof}

\subsection{Invertibility via co-analytic coefficients}\label{sec:coefficient-condition}\mbox{}

Let $h$ be a bounded harmonic function on the disk $\mathbb D$. In this subsection, we establish a sufficient condition for $T_h$ to be invertible from the co-analytic coefficients of $h$. The main result of this subsection is the following theorem,  which generalizes the result for harmonic polynomial symbols in \cite[Theorem 4.8]{GZ} to the case of general harmonic symbols.

\begin{thm}\label{main2}
Let $h\in L^\infty(\D)$ be a harmonic function  on $\D$ and let
\begin{align*}
h(z)=\sum_{n=0}^\infty\alpha_nz^n+\sum_{n=1}^\infty\beta_n\overline z^{n},
\end{align*}
where $\alpha_n \ (n=0,1,2,\cdots)$ and $\beta_n\ (n=1, 2,\cdots)$ are complex constants.
Denote
\begin{align*}
S=\sum_{n=1}^\infty|\beta_n|,\qquad \delta=\inf_{z\in\D}|h(z)|.
\end{align*}
If  $\delta>\frac{S}{\sqrt{2}}$, then $T_h$ is invertible on $L_a^2$ and
$$
\|T_h^{-1}\|\leqslant\Bigl[\delta^2-\frac{1}{2}S^2\Bigr]^{-\frac{1}{2}}.
$$
\end{thm}
\begin{proof}
 By the condition that $\delta>\frac{S}{\sqrt{2}}$, we have that $S<\infty$. Define $g(z)=\sum\limits_{n=1}^{\infty}\beta_n\overline z^{\,n}$. Then
$$|g(z)|=\Biggl|\sum_{n=1}^{\infty}\beta_n\overline z^{\,n}\Biggr|\leqslant\sum_{n=1}^{\infty}|\beta_n||z|^n\leqslant S.$$
It follows that $g\in L^\infty(\D)$ and  $h-g\in H^\infty$. For any $f\in L_a^2$, we have $(h-g)f\in L_a^2$. Denote
$$
g_N(z)=\sum_{n=1}^{N}\beta_n\overline z^{\,n}.$$
Then
$$H_{g_N}f=(I-P)\bigg(\sum_{n=1}^{N}\beta_n\overline z^{\,n}f\bigg)=\sum_{n=1}^{N}\beta_nH_{\overline z^{\,n}}f.$$
Since
$$\lim_{N\to\infty}\sup_{z\in\overline\D}|g(z)-g_N(z)| \leqslant \lim_{N\to\infty}\sum_{n=N}^\infty|\beta_n|=0,$$
we have
\begin{align*}
\|H_gf-H_{g_N}f\|_2=\|(I-P)[(g-g_N)f]\|_2\leqslant \|(g-g_N)f\|_2\leqslant\|g-g_N\|_\infty\|f\|_2,
\end{align*}
to obtain
$$\lim_{N\to\infty}\|H_gf-H_{g_N}f\|_2=0.$$
This implies that
\begin{align*}
H_hf=H_gf=\sum_{n=1}^\infty\beta_nH_{\overline z^{\,n}}f, \ \ \ \ f\in L_a^2.
\end{align*}

Since $\|H_{\overline{z}^n}\|\leqslant \frac{\sqrt{2}}{2}$
for all $n\geqslant 1$ (which follows from a routine calculation), we have that
\begin{align*}
\|H_hf\|_2\leqslant\sum_{n=1}^\infty|\beta_n|\|H_{\overline z^{\,n}}f\|_2\leqslant\frac{1}{\sqrt{2}}\sum_{n=1}^\infty|\beta_n|\|f\|_2
=\frac{S}{\sqrt{2}}\|f\|_2,\ \ \ \  f\in L_a^2.
\end{align*}
Set
\begin{align*}
\gamma=\Bigl(\delta^2-\frac{S^2}{2}\Bigr)^{\frac{1}{2}}>0.
\end{align*}
Then we have
\begin{align}\label{Th}
\begin{split}
\|T_hf\|_2^2&=\|hf\|_2^2-\|H_hf\|_2^2\geqslant\Bigl(\delta^2-\frac{S^2}{2}\Bigr)\|f\|_2^2=\gamma^2\|f\|_2^2,\qquad f\in L_a^2,
\end{split}
\end{align}
to get that  $T_h$ is bounded below on $L_a^2$.

In order to obtain the same lower bound for the Toeplitz operator $T_h^*$, we  consider $h_r(z)=h(rz)$  with $0\leqslant r<1$. Notice that
\begin{align*}
\inf_{z\in\D}|h_r(z)|\geqslant\delta,\qquad S_r:=\sum_{n=1}^\infty|\beta_n|r^n\leqslant S.
\end{align*}
Applying (\ref{Th})  to $h_r$, we obtain
\begin{align*}
\|T_{h_r}f\|_2\geqslant\gamma\|f\|_2,\qquad f\in L_a^2, \quad 0\leqslant r<1.
\end{align*}
For each $0\leqslant r<1$, we have that
\begin{align*}
h_r\in C(\overline\D)\qquad \mathrm{and} \ \ \ \ \inf_{z\in\overline\D}|h_r(z)|\geqslant\delta>0.
\end{align*}
By Lemma \ref{Toeplitz F index}, $T_{h_r}$ is a  Fredholm operator and
\begin{align*}
\operatorname{index}(T_{h_r})=-\operatorname{wind}(h_r|_{\partial\D},0)=0.
\end{align*}
Since  $\ker(T_{h_r})=\{0\}$, we deduce  that $T_{h_r}$ is invertible and
\begin{align*}
\|(T_{h_r}^*)^{-1}\|=\|(T_{h_r}^{-1})^*\|=\|T_{h_r}^{-1}\|\leqslant\frac{1}{\gamma}.
\end{align*}
Consequently,
\begin{align*}
\|T_{h_r}^*f\|_2\geqslant\gamma\|f\|_2,\qquad f\in L_a^2,\quad 0\leqslant r<1.
\end{align*}

Using $T_{h_r}^*=T_{\overline{h}_r}$, we have that
\begin{align*}
\|T_{h_r}^*f-T_h^*f\|_2^2
&=\bigl\|P\bigl[(\overline{h}_r-\overline h)f\bigr]\bigr\|_2^2
\leqslant\int_\D|h(rz)-h(z)|^2|f(z)|^2\,dA(z)
\end{align*}
for each $f\in L_a^2$.
Since $h(rz)$ converges to $h(z)$ pointwise as $r\to 1^-$  and
\begin{align*}
|h(rz)-h(z)|^2|f(z)|^2\leqslant4\|h\|_\infty^2|f(z)|^2,
\end{align*}
the dominated convergence theorem yields
\begin{align*}
\lim_{r\to 1^-}\int_\D|h(rz)-h(z)|^2|f(z)|^2\,dA(z)=0.
\end{align*}
It follows that
$$ \lim_{r\to 1^-}\|T_{h_r}^*f-T_h^*f\|_2=0,$$
which gives
$$\|T_h^*f\|_2=\lim_{r\to1^-}\|T_{h_r}^*f\|_2\geqslant\gamma\|f\|_2,\qquad f\in L_a^2.$$
 Combining this and (\ref{Th}) yields  that both $T_h$ and $T_h^*$ are bounded below on $L_a^2$. So, $T_h$ is invertible on  $L_a^2$ and
\begin{align*}
\|T_h^{-1}\|\leqslant\frac{1}{\gamma}
=\Bigl(\delta^2-\frac{S^2}{2}\Bigr)^{-\frac{1}{2}},
\end{align*}
finishing the proof of Theorem \ref{main2}.
\end{proof}

\subsection{Invertibility via the argument of the symbol} \mbox{}

In this subsection, using continuous arguments of harmonic symbols, we obtain a third sufficient condition for the invertibility of Toeplitz operators with harmonic symbols.

\begin{thm}\label{main3}
Let $h\in C(\overline{\D})$ be  harmonic on $\D$ and nonvanishing
on the closed disk $\overline{\D}$. Let $\theta$ be a continuous real-valued argument
of $h$ on $\overline{\D}$, and let $\widehat{\theta}\in C(\overline{\D})$
be the harmonic extension of $\theta|_{\partial\D}$ to $\D$.
If
\begin{align*}
\max_{z\in\overline{\D}}\bigl(\theta(z)-\widehat{\theta}(z)\bigr)
-\min_{z\in\overline{\D}}\bigl(\theta(z)-\widehat{\theta}(z)\bigr)<\pi,
\end{align*}
then $T_h$ is invertible on $L_a^2$.
\end{thm}

\begin{proof}
By Lemma \ref{argument}, we may take $\theta\in C(\overline{\D})$
with $h=|h|e^{\ii\theta}$ on $\overline{\D}$. Let $f=\theta-\widehat{\theta}$ and set
$$
m=\min_{z\in \overline{\D}}f(z),\qquad M=\max_{z\in \overline{\D}}f(z),\qquad
\alpha=\frac{M+m}{2}.
$$
Since $m\leqslant f(z)\leqslant M$ and $M-m<\pi$,
$$
|f(z)-\alpha|\leqslant\frac{M-m}{2},\qquad
\varepsilon:=\frac{\pi}{2}-\frac{M-m}{2}>0.
$$
By uniform continuity of $\widehat{\theta}$ on $\overline{\D}$, we can choose $\delta>0$ such that for any $z, w\in \overline \D$,
$$
|\widehat{\theta}(z)-\widehat{\theta}(w)|<\varepsilon
$$
when $|z-w|<\delta.$
Fix $r\in(0,1)$ with $1-r<\delta$. For $z\in\overline{\D}$, using
$|z-rz|=(1-r)|z|\leqslant 1-r<\delta$, we have that
\begin{align}\label{pi/2}
\begin{split}
|\theta(z)-\widehat{\theta}(rz)-\alpha|
&=\bigl|f(z)-\alpha+\widehat{\theta}(z)-\widehat{\theta}(rz)\bigr|\\
&\leqslant |f(z)-\alpha|+|\widehat{\theta}(z)-\widehat{\theta}(rz)|\\
&<\frac{M-m}{2}+\varepsilon=\frac{\pi}{2}.
\end{split}
\end{align}

By Lemma \ref{Toeplitz F index}, we conclude that $T_h$ is a Fredholm operator on $L_a^2$ and its Fredholm  index is given by
$$
\index(T_h)=-\wind(h(\partial\D),0)
=-\frac{\theta(e^{2\pi\ii})-\theta(1)}{2\pi}=0.
$$
This implies that $\operatorname{dim}\ker (T_h^*)=\dim\ker (T_h)$. Therefore, to show that $T_h$ is invertible,  it suffices to show that $\ker (T_h)=\{0\}$.

Let $u\in\ker (T_h)$. For any $F\in H^\infty$, we have
\begin{align}\label{Re Fu}
0=\re\langle T_hu,Fu\rangle=\re\int_{\D}h(z)u(z)\overline{F(z)u(z)}\,dA(z)=\int_{\D}\re\bigl[h(z)\overline{F(z)}\bigr]|u(z)|^2\,dA(z).
\end{align}
Letting $v$ be a harmonic conjugate of $\widehat{\theta}$ on the simply connected disk $\D$, then we have
$$
g:=\ii(\widehat{\theta}+\ii v)=-v+\ii\widehat{\theta}
$$
is analytic on $\mathbb D$.
For the $r\in(0,1)$ fixed before, define $$F(z)=e^{g(rz)+\ii\alpha}, \ \ \ z\in\D.$$
Then $F$ is analytic on $\D$ and
$$
F(z)=e^{-v(rz)}e^{\ii(\widehat{\theta}(rz)+\alpha)},\qquad
\sup_{z\in \mathbb D}|F(z)|<\infty.
$$
Substituting this $F$ into (\ref{Re Fu}) yields
$$
0=\int_{\D}|h(z)|e^{-v(rz)}
\cos\bigl[\theta(z)-\widehat{\theta}(rz)-\alpha\bigr]|u(z)|^2\,dA(z).
$$
By \eqref{pi/2}, $$\cos\bigl[\theta(z)-\widehat{\theta}(rz)-\alpha\bigr]>0.$$
It follows that $u=0$, and so
$\ker (T_h)=\{0\}$.  This completes the proof of Theorem \ref{main3}.
\end{proof}

In the rest of this subsection, we give an example to show that Theorem \ref{main3} applies to
a harmonic symbol which satisfies neither the condition in
Theorem \ref{main1} nor that in Theorem \ref{main2}.

\begin{exam}
Let
\begin{align*}
h(z)=e^{2z}+e^{-2\overline{z}},\qquad z\in\overline{\D}.
\end{align*}
Clearly, $h$ is harmonic on $\D$ and continuous on $\overline{\mathbb D}$.
Writing $z=x+\ii y$, we have
\begin{align*}
h(z)=e^{2x+2\ii y}+e^{-2x+2\ii y}
=(e^{2x}+e^{-2x})e^{2\ii y},
\end{align*}
and hence $|h(z)|\geqslant 2$ on the closed unit disk $\overline{\mathbb D}$.  Moreover, we may take
$
\theta(z)=2\operatorname{Im}(z)
$
as a continuous argument of $h$ on $\overline{\D}$.

Let $\widehat{\theta}$ be the harmonic extension of
$\theta|_{\partial\D}$ to $\D$. Since $\theta-\widehat{\theta}$
is harmonic on $\D$, continuous on $\overline{\D}$ and
vanishes on $\partial\D$, it follows from the maximum principle
$\theta(z)=\widehat{\theta}(z), \ z\in\overline{\D}$. Thus, we have
\begin{align*}
\max_{z\in\overline{\D}}
\bigl(\theta(z)-\widehat{\theta}(z)\bigr)
-\min_{z\in\overline{\D}}
\bigl(\theta(z)-\widehat{\theta}(z)\bigr)
=0<\pi,
\end{align*}
which yields that $T_h$ is invertible on $L_a^2$ by Theorem \ref{main3}.

On the other hand, since
\begin{align*}
\inf_{z\in\D}|h(z)|=2
\quad\text{and}\quad
\|h\|_\infty=e^2+e^{-2},
\end{align*}
we have
\begin{align*}
\frac{\inf\limits_{z\in\D}|h(z)|}{\|h\|_\infty}
=\frac{2}{e^2+e^{-2}}<e^{-\frac12}.
\end{align*}
Therefore, $h$ does not satisfy
the condition  in Theorem \ref{main1}.

Furthermore, expanding $h$ into a series, we obtain
\begin{align*}
h(z)
=2+\sum_{n=1}^{\infty}\frac{2^n}{n!}z^n
+\sum_{n=1}^{\infty}\frac{(-2)^n}{n!}\overline{z}^{n}.
\end{align*}
Using the notation in Theorem \ref{main2}, we have
\begin{align*}
S=\sum_{n=1}^{\infty}|\beta_n|
=\sum_{n=1}^{\infty}\frac{2^n}{n!}
=e^2-1.
\end{align*}
It follows that
\begin{align*}
\inf_{z\in\D}|h(z)|=2
<\frac{e^2-1}{\sqrt{2}}
=\frac{S}{\sqrt{2}},
\end{align*}
which shows that $h$ does not satisfy the condition in
Theorem \ref{main2} either.
\end{exam}

\subsection{Toeplitz operators with symbols of the form $\overline{z}+g$, $g\in H^\infty$}\mbox{}

In the last subsection of Section \ref{S3}, we consider the invertibility problem for Toeplitz operators induced by a special class of harmonic functions $h$, namely, $h=\overline{z}+g$ with $g\in H^\infty$.  The main theorem  of this subsection is as follows, which  shows that the answer to the Douglas question on the Bergman space is affirmative for this class of harmonic functions. This extends the conclusion of \cite[Theorem 3.1]{WZ} to a more general case.

\begin{thm}\label{main4}
Let $g\in H^\infty$ and $h(z)=\overline {z}+g(z)$. If
$\delta:=\inf\limits_{z\in\D}|h(z)|>0$,
then $T_h$ is invertible on the Bergman space $L_a^2$.
\end{thm}

\begin{proof}
First, we prove that $\ker(T_h)=\{0\}$. Suppose that $T_hf=0$ for a nonzero $f\in L_a^2$. Write
$$
f(z)=\sum_{n=0}^{\infty}a_nz^n,
\qquad \|f\|_2^2=\sum_{n=0}^{\infty}\frac{|a_n|^2}{n+1}.$$
Define
$$
G(z)=\int_0^1 f(tz)\,dt.$$
Then we have
$$G(z)=\int_{0}^1\sum_{n=0}^{\infty}a_nt^nz^n\,dt=\sum_{n=0}^{\infty}\frac{a_n}{n+1}z^n$$
and  $G$ is analytic on $\mathbb D$.
Moreover,
$$G(z)+zG'(z)=[zG(z)]'=\bigg[\sum_{n=0}^{\infty}\frac{a_n}{n+1}z^{n+1}\bigg]'=\sum_{n=0}^{\infty}a_nz^n=f(z).$$

Since the Taylor polynomials of $f$ converge in $L_a^2$ and $T_{\overline z}$ is bounded, we have
\begin{align*}
T_{\overline z}f
&=P(\overline zf)=P\bigg(\overline z\sum_{n=0}^{\infty}a_nz^n\bigg)=\sum_{n=0}^{\infty}a_nP(\overline z z^n)
=\sum_{n=1}^{\infty} \frac{n a_n}{n+1}z^{n-1},
\end{align*}
where the fourth equality is due to
$P(\overline {z} z^n)=\frac{n}{n+1}z^{n-1}$ for $n\geqslant1$.
Noting that $T_{\overline z}f=G'$, we obtain that
\begin{align*}
0=T_hf
&=T_{\overline{z}+g}f=G'+gf=G'+g(G+zG')=(1+zg)G'+gG.
\end{align*}

Next, we are going to estimate $|G|$ near the unit circle.  For $|z|=r\in(0,1)$, we have by the Cauchy--Schwarz inequality that
\begin{align*}
|G(z)|^2
&\leqslant \bigg(\sum_{n=0}^{\infty}\frac{|a_n|^2}{n+1}\bigg)
       \bigg(\sum_{n=0}^{\infty}\frac{r^{2n}}{n+1}\bigg)=\frac{\|f\|_2^2}{r^2}\,\bigg(\sum_{n=1}^{\infty}\frac{r^{2n}}{n}\bigg)
=-\|f\|_2^2\,\frac{\log(1-r^2)}{r^2}.
\end{align*}
Define $$\Psi(z)=(1-|z|^2)|G(z)|^2,\ \ \ \ z\in \mathbb D.$$ Then the above estimate gives
$$
0\leqslant\sup_{|z|=r}\Psi(z)
\leqslant -\|f\|_2^2\frac{(1-r^2)\log(1-r^2)}{r^2}.
$$
Let
\begin{align*}
\Psi_0(z)=
\begin{cases}
\Psi(z),&z\in\D,\\
0,&z\in\partial \D.
\end{cases}
\end{align*}
Since
$\lim\limits_{r\to 1^-}\sup\limits_{|z|=r}\Psi(z)=0$, $\Psi_0$
is continuous on $\overline\D$ and attains its maximum $M$ there.
Since $f=G+zG'\not\equiv0$, we have $G\not\equiv0$, and hence $M>0$.
Moreover, $\Psi_0=0$ on $\partial\D$ implies the maximum is attained
at some $\zeta\in\D$. In particular, $G(\zeta)\ne0$ and
$\partial\Psi(\zeta)=0$, where
$\partial \Psi=\frac{\partial \Psi}{\partial z}$.
On the other hand,
\begin{align*}
\partial\Psi(z)
&=\big[\partial(1-z\overline z)\big]G(z)\overline{G(z)}
 +(1-z\overline z)G'(z)\overline{G(z)}\\
&=-\overline z|G(z)|^2+(1-|z|^2)G'(z)\overline{G(z)}.
\end{align*}
Multiplying the identity for $\partial\Psi$ by $p:=1+zg$ and using $pG'=-gG$, we obtain
\begin{align*}
p(z)(\partial\Psi)(z)
&=-\overline z\,p(z)|G(z)|^2
  +(1-|z|^2)p(z)G'(z)\overline{G(z)}\\
&=-\bigl[\overline z(1+zg(z))+(1-|z|^2)g(z)\bigr]|G(z)|^2\\
&=-h(z)|G(z)|^2.
\end{align*}
Then $G(\zeta)\ne0$ and $\partial\Psi(\zeta)=0$ imply $h(\zeta)=0,$
which contradicts $|h(\zeta)|\geqslant\delta>0$. This implies that $\ker(T_h)=\{0\}$.

To show that $T_{h}$ is invertible on $L_a^2$, we need only  to prove it is surjective. In fact, we will show that $T_h$ is a Fredholm operator with
 index zero.  Since $T_p=I+T_zT_g$ and
$T_h=T_{\overline z}+T_g=T_z^*+T_g$, we have
\begin{align*}
T_h-T_z^*T_p=T_z^*+T_g-T_z^*(I+T_zT_g)=(I-T_z^*T_z)T_g,
\end{align*}
where $I$ is the identity operator on $L_a^2$. Since $I-T_z^*T_z$ is compact, we find
that $T_h-T_z^*T_p$ is also compact.

We now determine the zeros of $p$.
Since $\lim\limits_{r\to1^-}[r\delta-(1-r^2)]=\delta>0$, we can choose
$r_0\in(0,1)$ so that $c:=r_0\delta-(1-r_0^2)>0$.
Since $p(z)=zh(z)+1-|z|^2$,
we have
\begin{equation}\label{zero}
|p(z)|\geqslant |z|\delta-(1-|z|^2)\geqslant c,
\qquad r_0\leqslant|z|<1.
\end{equation}
Hence every zero of $p$ lies in $\{z\in \mathbb C: |z|<r_0\}$.

Let $\gamma_r(\theta)=re^{\ii\theta}$, $0\leqslant\theta\leqslant2\pi$,
parametrize the circle $|z|=r$ counterclockwise for $0<r\leqslant1$.
To count the zeros of $p$, fix $r\in (r_0, 1)$ and consider the curves
$$H_t(\theta)=\gamma_r(\theta)h(\gamma_r(\theta))+t(1-r^2),
\qquad 0\leqslant t\leqslant1.$$
The function $H_t(\theta)$ is continuous in $(\theta,t)$ and
$$H_t(0)=H_t(2\pi),\qquad
|H_t(\theta)|\geqslant r\delta-(1-r^2)>c>0.$$
Thus the curves $H_t$ form a homotopy in $\mathbb C\backslash\{0\}$ with
$$H_0=\gamma_r\cdot(h\circ\gamma_r),\qquad H_1=p\circ\gamma_r.$$

The circle $\gamma_r$ winds once around the origin. Recall that $h$ is continuous
and nonvanishing on the closed disk $\{z\in \mathbb C: |z|\leqslant r\}$.
As in the proof of \cite[Corollary 3.3]{GZZ}, we have  $\wind(h\circ\gamma_r,0)=0$.
By homotopy invariance and the product rule for winding numbers,
\begin{align*}
\wind(p\circ\gamma_r,0)=\wind\bigl(\gamma_r\cdot(h\circ\gamma_r),0\bigr)
=\wind(\gamma_r,0)+\wind(h\circ\gamma_r,0)=1+0=1.
\end{align*}
The argument principle now shows that $p$ has exactly one zero in
$\{z\in \mathbb C: |z|<r\}$, counting multiplicity. By \eqref{zero}, all zeros of
$p$ in $\D$ already lie in $\{z\in \mathbb C:|z|<r_0\}$. It follows that $p$ has exactly one zero
$\alpha$ in $\D$ with $|\alpha|<r_0$, and this zero is simple.

Thus, we can write $p(z)=(z-\alpha)u(z)$, where $u$ is analytic and nonvanishing on $\D$.
On $\{z\in \mathbb C: r_0\leqslant|z|<1\}$, by  \eqref{zero} and
$r_0-|\alpha|\leqslant|z-\alpha|<1+|\alpha|$ we have
$$
\frac{c}{1+|\alpha|}\leqslant |u(z)|\leqslant\frac{1+\|g\|_\infty}{r_0-|\alpha|}.
$$
It follows that
$u$ and $\frac{1}{u}$ are both in  $H^\infty$, and so $T_{u}$ is invertible on $L_a^2$.
Since $T_p=T_{z-\alpha}T_u$ and $T_{z-\alpha}$  is a Fredholm operator with Fredholm index $-1$, we have
$$\index(T_p)=\index(T_{z-\alpha})+\index(T_u)=-1+0=-1.$$
Thus $T_z^*T_p$ is also a Fredholm operator. Recall we have shown that $T_h-T_z^*T_p$ is compact. Then
$$
\index(T_h)=\index(T_z^*T_p)=\index(T_z^*)+\index(T_p)=1-1=0.$$
This implies that $\mathrm{ker}(T_h^*)=\{0\}$, since we have proved that $\mathrm{ker}(T_h)=\{0\}$. Therefore, $T_h$ is invertible on $L_a^2$. This finishes the proof of Theorem \ref{main4}.
\end{proof}

\section{A negative answer to the Douglas question on the Bergman space}\label{S4}

In this section, we aim to construct a bounded harmonic function $h$ which is invertible in $L^\infty(\mathbb{D})$, while the Toeplitz operator with symbol $h$ is not invertible on the Bergman space $L_a^2$. Consequently, the answer to the Douglas question on the Bergman space (Question \ref{DB}) is negative for general harmonic symbols.

The main result of this section is contained in the following theorem.

\begin{thm}\label{M0}
There exists a bounded harmonic function  $h$ on $\mathbb D$ such that $h$ is invertible
in $L^\infty(\mathbb D)$, but the Toeplitz operator $T_h$ is not invertible on the Bergman space $L_a^2$.
\end{thm}

It is well-known that characterizing the kernels of Toeplitz operators on the Bergman space of the unit disk is quite difficult. However, for Toeplitz operators on the Bergman space  of  an annulus, characterizing their kernels is relatively easier. Indeed, we have the following result, which is the key lemma in the proof of Theorem \ref{M0}.

\begin{lem}\label{4.1.1}
There exist a (nonzero) bounded harmonic function $H$ on an annulus $\Omega\subset \mathbb D$ and a nonzero function $f\in L_a^2(\Omega)$ such that  $f\in \mathrm{ker}(T_H^\Omega)$. Here, $L_a^2(\Omega)$ is the Bergman space of $\Omega$ and  $T_H^\Omega$ is the Toeplitz operator with symbol $H$ on $L_a^2(\Omega)$.
\end{lem}

\begin{proof}
To construct such a function  $H$, we first seek a Toeplitz operator with a nontrivial kernel on the annulus
$$
 \Omega=\{\zeta\in\mathbb C:\rho<|\zeta|<1\},\qquad \rho=e^{-6\pi}.
$$
Here both $\log|\zeta|$ and $\frac{1}{\zeta}$ are bounded, and the latter is analytic.

Let $P_\Omega$ be the orthogonal projection from $L^2(\Omega,dA)$ onto  $L_a^2(\Omega)$. Now we need to find a nonzero function $f\in L_a^2(\Omega)$ such that
$$
 T_H^\Omega f=P_\Omega(Hf)=0.
$$
It follows that $Hf$ must be orthogonal to every function in $L_a^2(\Omega)$.
 Given a bounded harmonic function $F$ and a bounded analytic function $f$ without zeros in $\mathbb D$, we can obtain $Hf$ by subtracting from $Ff$ its orthogonal projection onto $L_a^2(\Omega)$. Indeed,
$$
 P_\Omega\bigl[Ff-P_\Omega(Ff)\bigr]=P_\Omega(Ff)-P_\Omega^2(Ff)=0,
$$
which implies that we can take $Hf=Ff-P_\Omega(Ff)$. Dividing by $f$ gives
\begin{equation}\label{correction}
 H=F-\frac{P_\Omega(Ff)}{f},
\end{equation}
which is harmonic. It remains to choose $F$ and $f$ so that the function in \eqref{correction} is  bounded and  its  modulus is bounded below by a positive constant.

Write $r=|\zeta|$ for $\zeta\in \Omega$. Note  that  the functions $\zeta^k$ $(k\in\mathbb Z)$ form an orthogonal basis for $L_a^2(\Omega)$. For any bounded radial function $\varphi$ on $[\rho,1]$, we have $$\langle \varphi(r)\zeta^k,\zeta^j\rangle_{L^2(\Omega)}=0 \ \ \ \   (j\neq k).$$ Furthermore,
\begin{equation}\label{radial}
 P_\Omega\bigl(\varphi(r)\zeta^k\bigr)
 =\frac{\langle \varphi(r)\zeta^k,\zeta^k\rangle_{L^2(\Omega)}}{\|\zeta^k\|_2^2}\,\zeta^k
 =\frac{\int_\rho^1 \varphi(r)r^{2k+1}\,dr}{\int_\rho^1 r^{2k+1}\,dr}\,\zeta^k.
\end{equation}
Taking $k=-1$,  $\varphi(r)=\log|\zeta|$, and using $\log\rho=-6\pi$, we obtain
$$
 P_\Omega\biggl(\frac{\log r}{\zeta}\biggr)
 =\frac{\int_\rho^1\log r\,\frac{dr}{r}}{\int_\rho^1\frac{dr}{r}}\,\frac{1}{\zeta}
 =\frac{\log\rho}{2\zeta}=-\frac{3\pi}{\zeta}.
$$
Thus, if we take $F=\log r$ and $f=\frac{1}{\zeta}$ in \eqref{correction}, then
$$
 Y(\zeta):=\log r-\zeta P_\Omega\biggl(\frac{\log r}{\zeta}\biggr)=3\pi+\log r.
$$
Although $\frac{1}{\zeta}\in \mathrm{ker}(T_Y^\Omega)$,
 the real-valued function $Y$ vanishes on the circle $\{\zeta\in \Omega: |\zeta|=e^{-3\pi}\}$.

Therefore, we look for a purely imaginary term that is nonzero on this circle. To this end, multiplying \eqref{correction} by $\zeta f$ gives that
$$
 (\zeta f)H=\zeta\bigl[Ff-P_\Omega(Ff)\bigr].
$$
By \eqref{radial}, we have
$$
 P_\Omega(\overline\zeta)= P_\Omega(r^2\zeta^{-1})=\frac{\int_\rho^1r\,dr}{\int_\rho^1\frac{dr}{r}}\,\frac{1}{\zeta}
 =\frac{\alpha}{\zeta},
$$
where $\alpha=\frac{1-\rho^2}{12\pi}$.
It follows that
$$
 \zeta\bigl[\mathrm{i}\overline\zeta-P_\Omega(\mathrm{i}\overline\zeta)\bigr]=\mathrm{i}(r^2-\alpha).
$$
Note that $r^2=\rho$ if $Y=0$. On the other hand,
$$
 \frac{\alpha}{\rho}=\frac{1-\rho^2}{12\pi \rho}=\frac{e^{6\pi}-e^{-6\pi}}{12\pi}>1,
$$
since $e^t-e^{-t}>2t$ ($t>0$). This implies that $\mathrm{i}(r^2-\alpha)$ is nonzero when $Y=0$.

The preceding calculations suggest choosing $F$ and $f$ such that $Ff$ contains both a real multiple of $\frac{\log r}{\zeta}$ and the term $\mathrm i\overline\zeta$. This can be achieved by adding $\overline\zeta$ to the harmonic factor $\log r$ and adding $\mathrm i$ to a real multiple of the analytic factor $\frac{1}{\zeta}$. Taking the coefficient of $\frac1\zeta$ to be $2$, we define
$$
 F(\zeta)=\log|\zeta|+\overline\zeta,\qquad f(\zeta)=\frac{2}{\zeta}+\ii.
$$
Then we have  $|\zeta f(\zeta)|=|2+\mathrm{i}\zeta|>1$ and
$$
 Ff=\frac{2\log r}{\zeta}+\ii\overline\zeta+\ii\log r+\frac{2\overline\zeta}{\zeta}.
$$
Using  \eqref{radial} again, we get that
\begin{align*}
\begin{cases}
 P_\Omega(\log r)=\frac{\int_\rho^1 r\log r\,dr}{\int_\rho^1 r\,dr}
 =-\frac{1}{2}+\frac{6\pi\rho^2}{1-\rho^2},\vspace{3mm}\\
 P_\Omega\Big(\frac{\overline\zeta}{\zeta}\Big)
 =\frac{\int_\rho^1 r^{-1}\,dr}{\int_\rho^1 r^{-3}\,dr}\,\frac{1}{\zeta^2}
 =\frac{12\pi\rho^2}{1-\rho^2}\,\frac{1}{\zeta^2}.
 \end{cases}
\end{align*}
Let $\beta=\frac{12\pi\rho^2}{1-\rho^2}$ and $\gamma=P_\Omega(Y)=3\pi+P_\Omega(\log r)$. Since $\rho=e^{-6\pi}$, we have
$$
 \beta=\frac{12\pi}{e^{12\pi}-1},\qquad
 \alpha=\frac{1}{12\pi+\beta},\qquad
\gamma=3\pi-\frac{1-\beta}{2}.
$$
Note that $0<\beta<1$ since $e^t>1+t$ ($t>0$), and $$1>\alpha=\frac{1}{12\pi+\beta}>\frac{1}{39+1}=\frac{1}{40}.$$
Moreover,
using $-\frac{6\pi}{\zeta}-3\pi\ii=-3\pi f$ gives
\begin{align*}
 P_\Omega(Ff)=-\frac{6\pi}{\zeta}+\frac{\ii \alpha}{\zeta}+\ii(\gamma-3\pi)+\frac{2\beta}{\zeta^2}=-3\pi f+\frac{\ii \alpha}{\zeta}+\ii \gamma+\frac{2\beta}{\zeta^2}.
\end{align*}
Substituting the above equation into \eqref{correction} and using $f=\frac{2+\ii\zeta}{\zeta}$, we arrive at
\begin{equation}\label{annulus}
 H(\zeta)=3\pi+\log|\zeta|+\overline\zeta-
 \frac{\ii(\gamma\zeta+\alpha)+\frac{2\beta}{\zeta}}{2+\ii\zeta}.
\end{equation}
Since $|\zeta|>\rho$ and $|2+\ii\zeta|>1$, all the terms in \eqref{annulus} are bounded. Therefore, $H$ is bounded and harmonic on $\Omega$, and $T_H^\Omega f=0$. This completes the
proof of Lemma \ref{4.1.1}.
\end{proof}

Based on the function $H$ obtained in Lemma \ref{4.1.1}, we can construct a bounded harmonic function $h$ on $\mathbb D$ such that it has the same range as $H$. To this end,  we need to  seek an analytic map $p$ of $\D$ onto $\Omega$. As $\rho = \mathrm{e}^{-6\pi}$, we  first map $\mathbb{D}$ onto $\{v \in \mathbb{C} : -6\pi < \operatorname{Re} (v) < 0\}$, and then take the exponential. Because $w=\frac{1+z}{1-z}$ maps $\D$ onto the right half-plane, the desired function $p$ can be defined by
\begin{align}\label{p}
 p(z)=\exp\bigg\{-3\pi+6\mathrm{i}~\mathrm{Log}\Big(\frac{1+z}{1-z}\Big)\bigg\},\qquad z\in\D.
\end{align}
Here,
$\mathrm{Log} w=\log|w|+\mathrm{i}~\mathrm{arg} (w)$ and $\log|w|$ denotes the real natural logarithm of $|w|$, and $\arg(w)$ stands for the principal argument of $w$.

Since $p$ is analytic, $H\circ p$ is bounded and harmonic on $\D$. Writing $u(z)=3\pi+\log|p(z)|$ and substituting $\zeta=p(z)$ in \eqref{annulus}, we obtain
\begin{align}\label{h}
 h(z)=H(p(z))=u(z)+\overline{p(z)}
 -\frac{\mathrm{i}[\gamma p(z)+\alpha]+\frac{2\beta}{p(z)}}{2+\mathrm{i} p(z)}, \ \ \ \ z\in\D.
 \end{align}

\begin{lem}\label{4.1.2}
The harmonic function $h$ constructed in  (\ref{h}) is invertible in $L^\infty(\mathbb D)$.
Moreover,  the function $H$ defined in Lemma \ref{4.1.1} satisfies that $\inf\limits_{\zeta\in \Omega}|H(\zeta)|>0$.
\end{lem}

\begin{proof}
Let $G(z)=2+\mathrm{i} p(z)$, $z\in \mathbb D$. Since
\begin{align*}
|p(z)|=e^{-3\pi-6\mathrm{arg} (\frac{1+z}{1-z})},
\end{align*}
we have  that
\begin{align*}
e^{-6\pi}<|p(z)|=e^{u(z)-3\pi}<1
\end{align*}
and
\begin{align*}
1<2-|p(z)|\leqslant |G(z)|\leqslant 2+|p(z)|<3
\end{align*}
for all $z\in \mathbb D$. Multiplying (\ref{h}) by $G$, we obtain
\begin{align}\label{hex:product}
\begin{split}
Gh=(2+\ii p)(u+\overline p)-\ii(\gamma p+\alpha)-\frac{2\beta}{p}=2u+\ii(|p|^2-\alpha)+\psi,
\end{split}
\end{align}
where
\begin{align*}
\psi(z)=\ii p(z)[u(z)-\gamma]+2\bigg[\overline {p(z)}-\frac{\beta}{p(z)}\bigg].
\end{align*}
Since $|G|<3$, it suffices to show that $|Gh|$ is bounded below by some positive constant on $\D$. As $u$ is real-valued, taking real and imaginary parts in \eqref{hex:product} gives
\begin{align*}
|\re(Gh)|\geqslant 2|u|-|\psi|,\qquad
|\im(Gh)|\geqslant \alpha-|p|^2-|\psi|.
\end{align*}
Next we estimate $|\psi|$. Note that
\begin{align}\label{hex:error}
|\psi|\leqslant |p||u-\gamma|+2\biggl||p|-\frac{\beta}{|p|}\biggr|
\leqslant |p||u-\gamma|+2\max\biggl\{|p|,\frac{\beta}{|p|}\biggr\}.
\end{align}
Using $|p|>e^{-6\pi}$ and $\beta e^{12\pi}=12\pi+\beta$, we obtain
\begin{align*}
\frac{\beta}{|p|}<\beta e^{6\pi}=(12\pi+\beta)e^{-6\pi}<41e^{-18}<\frac{1}{1000}.
\end{align*}

It remains to  estimate $|p||u-\gamma|$. Combining
$u-\gamma=\log|p|+3\pi-\gamma$, $0<3\pi-\gamma=\frac{1-\beta}{2}<\frac{1}{2}$ and
$\max\limits_{0<x<1}x|\log x|=\frac{1}{e}$, we have
\begin{align*}
|p||u-\gamma|\leqslant |p|\bigl|\log|p|\bigr|+|p|(3\pi-\gamma)<\frac{1}{e}+\frac{1}{2}<1.
\end{align*}
Since  $|p|<1$ and $\frac{\beta}{|p|}<1$, \eqref{hex:error} gives $|\psi|<1+2=3$.
Then
\begin{align*}
|Gh|\geqslant|\re(Gh)|\geqslant2|u|-|\psi|>2|u|-3.
\end{align*}
In particular, $|Gh|>1$ whenever $|u|\geqslant2$.

If $|u|<2,$ then
\begin{align*}
|p|=e^{u-3\pi}<e^{2-3\pi}<e^{-7}<\frac{1}{1000}.
\end{align*}
Since $0<\gamma<3\pi$, we also have $|u-\gamma|<2+3\pi<12$.
Combining \eqref{hex:error} and the estimate $\frac{\beta}{|p|}<\frac{1}{1000}$, we obtain
\begin{align*}
|p|^2+|\psi|\leqslant |p|^2+|p||u-\gamma|+2\max\biggl\{|p|,\frac{\beta}{|p|}\biggr\}
<\frac{1+12+2}{1000}=\frac{15}{1000}.
\end{align*}
Taking imaginary parts in \eqref{hex:product}, we conclude that
\begin{align*}
|\mathrm{Im}(Gh)|=\big||p|^2+\mathrm{Im}(\psi)-\alpha\big|\geqslant |\alpha|-|p|^2-|\psi|
>\frac{25}{1000}-\frac{15}{1000}=\frac{1}{100}.
\end{align*}
Hence $|Gh|\geqslant|\mathrm{Im}(Gh)|>\frac{1}{100}$. Therefore, we always have
$$|G(z)h(z)|>\frac{1}{100}, \ \ \ \ z\in \mathbb D.$$
Since $|G(z)|<3$ for all $z\in \mathbb D$, we derive that
\begin{align*}
|h(z)|\geqslant\frac{1}{300}, \ \ \ \ z\in \mathbb D.
\end{align*}
Since $p(\D)=\Omega$ and $h=H\circ p$, we also have $$\inf\limits_{\zeta\in \Omega}|H(\zeta)|=\inf\limits_{z\in \D}|h(z)|\geqslant \frac{1}{300}.$$
This finishes the proof of Lemma \ref{4.1.2}.
\end{proof}

Now we are ready to prove Theorem \ref{M0}.

\begin{proof}[Proof of Theorem \ref{M0}]

 Since $T_{H}^{\Omega}f=0$ does not directly imply that $T_h$ is not invertible on $L_a^2$, we further construct a family of unit vectors $\{g_{\varepsilon}\}_{0<\varepsilon<1}\subset L_a^2$ such that $\|T_h g_{\varepsilon}\|_2\to 0$ as $\varepsilon \to 0$.

Since the analytic polynomials are dense in $L_a^2$, it suffices to find
nonzero functions $f_\varepsilon\in L_a^2$ with $0<\varepsilon<1$ such that
\begin{align}\label{f_epsilon}
|\langle T_hf_\varepsilon,g\rangle|
=\biggl|\int_\D hf_\varepsilon\overline g\,dA\biggr|
\leqslant C\varepsilon\|f_\varepsilon\|_2\|g\|_2
\end{align}
for every analytic polynomial $g$, where $C$ is a positive constant independent of $\varepsilon$ and $g$.

By \eqref{hex:product} and the definition of $\psi$, we have
\begin{align*}
Gh=2u+\ii(|p|^2-\alpha)+\ii p(u-\gamma)+2\biggl(\overline p-\frac{\beta}{p}\biggr).
\end{align*}
Multiplying both sides by $\partial u=\frac{\partial u}{\partial z}$, we obtain
\begin{align*}
Gh\,\partial u=2u\,\partial u+\ii(|p|^2-\alpha)\partial u+\ii p(u-\gamma)\partial u
+2\biggl(\overline p-\frac{\beta}{p}\biggr)\partial u.
\end{align*}

Let $R(t)=e^{2t-6\pi}$\ $(-3\pi\leqslant t\leqslant3\pi)$.
Since $u=3\pi+\log|p|$, we have
$$
R(u)=e^{2u-6\pi}=|p|^2,$$
to get that $$p=\frac{R(u)}{\overline {p}},\qquad
\frac{1}{p}=\frac{\overline p}{R(u)}.$$
Write
\begin{align*}
\Phi(z,t)=2t+\ii(R(t)-\alpha)+\frac{\ii(t-\gamma)R(t)}{\overline{p(z)}}
       +2\overline{p(z)}\biggl(1-\frac{\beta}{R(t)}\biggr)
\end{align*}
and define
\begin{align*}
\Psi(z)=\int_{-3\pi}^{u(z)}\Phi(z,t)\,dt.
\end{align*}
Then we have
$$\partial\Psi(z) =\frac{\partial\Psi(z)}{\partial z}= \Phi(z,u(z))\,\partial u(z) + \int_{-3\pi}^{u(z)} \frac{\partial\Phi(z,t)}{\partial z}dt=\Phi(z,u(z))\,\partial u(z),$$
 where the second equality holds because $p$ is an analytic function. Similarly,
$$
\overline\partial\Psi(z)=\frac{\partial\Psi(z)}{\partial\overline z}=\Phi(z,u(z))\overline\partial u(z)+\int_{-3\pi}^{u(z)}\frac{\partial\Phi(z,t)}{\partial\overline z}\,dt.
$$
By the continuity of $\frac{\partial\Phi}{\partial\overline z}$ and $u$, the  integral above is continuous in $z$. Thus both $\partial\Psi$ and $\overline\partial\Psi$ are continuous on $\mathbb D$, and hence $\Psi\in C^1(\mathbb D)$.
 Moreover,
\begin{align*}
\partial u(z)=\frac{p'(z)}{2p(z)}=3\ii\biggl(\frac{1}{1+z}+\frac{1}{1-z}\biggr)=\frac{6\ii}{1-z^2},
\end{align*}
which yields that
\begin{align}\label{derivative}
\begin{split}
\partial\Psi(z)=G(z)h(z)\partial u(z)=\frac{6\ii\,G(z)h(z)}{1-z^2}.
\end{split}
\end{align}
Therefore,
\begin{align*}
h(z)\frac{G(z)}{1-z^2}=\partial\biggl(\frac{\Psi(z)}{6\ii}\biggr).
\end{align*}

In order to construct the function $f_{\varepsilon}$ satisfying (\ref{f_epsilon}), we define
\begin{align}\label{f}
f_\varepsilon(z)=(1-z^2)^\varepsilon\frac{G(z)}{1-z^2}=G(z)(1-z^2)^{\varepsilon-1} \ \ \ \ (z\in \mathbb D)
\end{align}
for $\varepsilon\in (0, 1)$.  Next we show $f_\varepsilon\in L_a^2$. Since $\operatorname{Re}(1-z^2)>0$, $(1-z^2)^{\varepsilon-1}=e^{(\varepsilon-1)\Log (1-z^2)}$ is analytic. Hence   $f_{\varepsilon}$ is analytic on $\D$. It remains to prove that $f_\varepsilon\in L^2(\D)$.
Since  $|G|<3$, we have
\begin{align*}
|f_\varepsilon(z)|^2=|G(z)|^2|1-z|^{2\varepsilon-2}|1+z|^{2\varepsilon-2}
\leqslant9\bigl(|1-z|^{2\varepsilon-2}+|1+z|^{2\varepsilon-2}\bigr).
\end{align*}
 Setting $w=1-z$ and using $|w|<2$, we get
\begin{align*}
\|f_\varepsilon\|_2^2\leqslant18\int_\D |1-z|^{2\varepsilon-2}\,dA(z)
\leqslant18\int_{\{w\in \mathbb C:|w|<2\}}|w|^{2\varepsilon-2}\,dA(w)
=\frac{9\times 2^{1+2\varepsilon}}{\varepsilon}<\infty,
\end{align*}
as required.

Let $g$ be an analytic polynomial.
By (\ref{derivative}),
\begin{align*}
6\ii hf_\varepsilon\overline g=(1-z^2)^\varepsilon\overline g\,\partial\Psi.
\end{align*}
Define
\begin{align*}
F(z)=(1-z^2)^\varepsilon\Psi(z)\overline{g(z)}, \ \  \ \ z\in \mathbb D.
\end{align*}
We first show that
$F(re^{\ii t})\to 0$ as $r\to1^-$ for a.e. $t\in[0,2\pi]$.
To begin with, we need to estimate $|\Psi(z)|$.
Recalling that $e^{-12\pi}=\beta\alpha$ and $(12\pi+\beta)\alpha=1$, we have
\begin{align*}
\int_{-3\pi}^{3\pi} R(t)\,dt=\frac{1-e^{-12\pi}}{2}=\frac{1-\beta\alpha}{2}=6\pi \alpha,\qquad
\int_{-3\pi}^{3\pi}\frac{1}{R(t)}\,dt=\frac{e^{12\pi}-1}{2}=\frac{6\pi}{\beta}.
\end{align*}
Using $1+\beta\alpha=(12\pi+2\beta)\alpha$, we obtain
\begin{align*}
\int_{-3\pi}^{3\pi} tR(t)\,dt=6\pi \alpha\gamma.
\end{align*}
It follows that $\int_{-3\pi}^{3\pi}\Phi(z,t)\,dt=0$, since $\overline{p(z)}$ is independent of $t$.
Thus, $\Psi$ can be rewritten as
\begin{align*}
\Psi(z)=\int_{-3\pi}^{u(z)}\Phi(z,t)\,dt=-\int_{u(z)}^{3\pi}\Phi(z,t)\,dt.
\end{align*}
Since $e^{-6\pi}<|p(z)|<1$ and $e^{-12\pi}\leqslant R(t)\leqslant 1$, we have
$$M:=\sup\{|\Phi(z,t)|: z\in\D,\ |t|\leqslant 3\pi\}<\infty.$$
Consequently,
\begin{align}\label{hex:bound}
|\Psi(z)|\leqslant M\min\{3\pi+u(z),3\pi-u(z)\}=M(3\pi-|u(z)|).
\end{align}

Note that
\begin{align*}
\lim_{r\to1^-}\frac{1+re^{\ii t}}{1-re^{\ii t}}
=\frac{1+e^{\ii t}}{1-e^{\ii t}}
=\frac{e^{\ii t}-e^{-\ii t}}{|1-e^{\ii t}|^2}\in\ii\R\backslash\{0\}
\end{align*}
for  $t\in(0,2\pi)\backslash\{\pi\}$ and
\begin{align*}
\frac{1+re^{\ii t}}{1-re^{\ii t}}
=\frac{1-r^2}{|1-re^{\ii t}|^2}+\ii\frac{2r\sin t}{|1-re^{\ii t}|^2}, \ \ \ \  r\in (0, 1).
\end{align*}
Recalling that $u(z)=-6\mathrm{arg}(\frac{1+z}{1-z})$, we have
\begin{align*}
\lim_{r\to1^-}|u(re^{\ii t})|
=6\lim_{r\to1^-}\biggl|\arg\bigg(\frac{1+re^{\ii t}}{1-re^{\ii t}}\bigg)\biggr|
=6\lim_{r\to1^-}\arctan\Big(\frac{2r|\sin t|}{1-r^2}\Big)
=3\pi.
\end{align*}
By \eqref{hex:bound} and the definition of $F$, we obtain
\begin{align*}
|F(re^{\ii t})|\leqslant 2^\varepsilon\|g\|_\infty|\Psi(re^{\ii t})|
\leqslant 2^\varepsilon M\|g\|_\infty(3\pi-|u(re^{\ii t})|),
\end{align*}
which shows that $F(re^{\ii t})\to0$ for a.e. $t\in[0,2\pi]$.
Then it follows from the dominated
convergence theorem that
\begin{align*}
\lim_{r\to1^-}\int_0^{2\pi}|F(re^{\ii t})|\,dt=0.
\end{align*}

Next, we are going to show $\int_\D\partial F\,dA=0$. Since $\partial\overline g=0$ and
$\partial(1-z^2)^\varepsilon=-2\varepsilon z(1-z^2)^{\varepsilon-1}$,
we have
\begin{align}\label{hex:identity}
\partial F=(1-z^2)^\varepsilon\overline g\,\partial\Psi
-2\varepsilon z(1-z^2)^{\varepsilon-1}\Psi\overline g
=6\ii hf_\varepsilon\overline g-2\varepsilon\frac{z\Psi}{G}f_\varepsilon\overline g.
\end{align}
Since $|G|>1$, the Cauchy--Schwarz inequality gives
\begin{align*}
\int_\D|\partial F(z)|\,dA(z)\leqslant
\bigl(6\|h\|_\infty+2\varepsilon\|\Psi\|_\infty\bigr)\|f_\varepsilon\|_2\|g\|_2<\infty.
\end{align*}
For fixed $r\in (0, 1)$,  applying Green's formula to the functions $\ii F$ and $F$
on the disk $\{z\in \mathbb C:|z|<r\}$ with its boundary oriented counterclockwise gives
\begin{align*}
\int_{\{z\in\mathbb C:|z|<r\}}\partial F(z)\,dA(z)
&=\frac{1}{2\pi}\iint_{\{z\in\mathbb C:|z|<r\}}(\partial_x F-\ii \partial_yF)(z)\,dxdy\\
&=\frac{1}{2\pi}\int_{\{z\in\mathbb C:|z|=r\}}F(z)(\ii\,dx+dy).
\end{align*}
 Parametrizing the circle counterclockwise by $z=re^{\mathrm{i}t}$ with $t\in [0,  2\pi]$, we obtain $$\mathrm{i}\,dx+dy=re^{-\mathrm{i}t}\,dt,$$ and so
\begin{align*}
\biggl|\int_{\{z\in\mathbb C:|z|<r\}}\partial F(z)\,dA(z)\biggr|
\leqslant\frac{r}{2\pi}\int_0^{2\pi}|F(re^{\ii t})|\,dt
\to0\qquad (r\to1^-).
\end{align*}
Since $\partial F$ is integrable on $\mathbb D$, the dominated convergence theorem yields
\begin{align*}
\int_\D\partial F(z)\,dA(z)=\lim_{r\to1^-}\int_{\{z\in\mathbb C:|z|<r\}}\partial F(z)dA(z)=0.
\end{align*}

Now integrating \eqref{hex:identity} over $\D$, we obtain
\begin{align*}
0=\int_\D\partial F\,dA
=6\ii\int_\D hf_\varepsilon\overline g\,dA
-2\varepsilon\int_\D\frac{z\Psi}{G}f_\varepsilon\overline g\,dA.
\end{align*}
It follows that
\begin{align*}
\int_\D hf_\varepsilon\overline g\,dA
=\frac{\varepsilon}{3\ii}\int_\D\frac{z\Psi}{G}f_\varepsilon\overline g\,dA.
\end{align*}
Using $|z|<1<|G(z)|$ and the  Cauchy--Schwarz inequality, we obtain
\begin{align*}
|\langle T_hf_\varepsilon,g\rangle|
=\frac{\varepsilon}{3}\biggl|\int_\D\frac{z\Psi}{G}f_\varepsilon\overline g\,dA\biggr|
\leqslant\frac{\varepsilon}{3}\|\Psi\|_\infty\int_\D|f_\varepsilon||g|\,dA
\leqslant\frac{\varepsilon}{3}\|\Psi\|_\infty\|f_\varepsilon\|_2\|g\|_2.
\end{align*}
This proves \eqref{f_epsilon} with $C=\frac{1}{3}\|\Psi\|_\infty$.
Consequently,
\begin{align*}
\|T_hf_\varepsilon\|_2
=\sup_{\substack{g\in L_a^2\\ \|g\|_2=1}}|\langle T_hf_\varepsilon,g\rangle|
\leqslant\frac{\varepsilon}{3}\|\Psi\|_\infty\|f_\varepsilon\|_2.
\end{align*}
By (\ref{f}), $f_{\varepsilon}\neq 0$ for each $\varepsilon\in (0, 1)$. Taking $g_{\varepsilon}=\frac{f_{\varepsilon}}{\|f_\varepsilon\|_2}$, we obtain
$$\|T_hg_\varepsilon\|_2\leqslant  \frac{\varepsilon}{3}\|\Psi\|_\infty\to0\  \ \ (\varepsilon\to 0^+). $$
Thus we deduce that $T_h$ is not bounded below on $L_a^2$ and hence is not invertible.
\end{proof}

\section{The invertibility of Toeplitz operators on the Hardy space}\label{S5}

The final section is devoted to the Douglas question on the Hardy space. Throughout this section, we use $\|f\|_2$ to denote the norm of $f$ in $L^2(\partial\mathbb{D})$.

\subsection{A sharper constant than that obtained by Nikol'ski\u{\i}}\mbox{}

The main result of this subsection is as follows, which  shows  that the constant
$\sqrt{\frac{4e}{4e+1}}\approx0.957$
in  Nikol'ski\u{\i}'s earlier conjecture concerning the Douglas question
on the Hardy space is not sharp.

\begin{thm}\label{main5}
Let $\varphi\in L^\infty(\partial\D)$,
and let $\widehat{\varphi}$ be the harmonic extension of $\varphi$.
If there exists a constant $\delta\in (0, 1)$ such that
\begin{align*}
\inf_{z\in\D}|\widehat{\varphi}(z)| \geqslant \delta\|\varphi\|_\infty>\frac{5}{6}\|\varphi\|_{\infty},
\end{align*}
then the Toeplitz operator $\T_\varphi$ is invertible
on the Hardy space $H^2$.
\end{thm}

Similar to  the proof of Theorem \ref{main1}, our aim is to obtain an
appropriate estimation for Hankel operators on the Hardy space $H^2$.
On the Hardy space, this amounts to estimating integrals of the following form:
\begin{align*}
\int_{\partial\D}\varphi ff_0\,dm,
\qquad f\in H^2,\quad f_0\in H_0^2,
\end{align*}
where $H_0^2=\{f\in H^2:f(0)=0\}$.
Observe that if $\widehat{\varphi}$ were analytic, the above
integral would vanish by the mean value property, since $f_0(0)=0$.
This observation suggests that we may use the submean inequality
to establish an estimate for such integrals when $\widehat{\varphi}$
is harmonic.
Precisely, we need to find a subharmonic function whose value at $0$ is zero and whose boundary integral involves the real part
of the weighted integral to be estimated.
Multiplying $ff_0$ by a suitable unimodular constant, we obtain
the desired estimate from the submean inequality.
Finally, by means of outer functions, we reduce the problem to
estimating the norm of a Hankel operator with a unimodular symbol
and thereby establish the invertibility of $\T_\varphi$.

The proof of Theorem \ref{main5} requires the following key lemma.

\begin{lem}\label{subharmonic}
Let $R>0$, $d=\bigl(\frac{3}{8}\bigr)^{\frac{1}{5}}$ and $J=(\log(Rd),\log R)$. Define two
real-valued functions by
\begin{align*}
g(x)=\frac{5}{4\big(1-\frac{e^{5x}}{R^5}\big)},\qquad
p(x)=\sqrt{g^2(x)-1},\qquad x\in J.
\end{align*}
If $h$ is  harmonic on $\mathbb D$ and
$Rd<|h(z)|<R$ for every $z\in\D$, then  the function
\begin{align}\label{V_f}
V_f
=p(\log|h|)|f|
 +g(\log|h|)\operatorname{Re}\Big(\frac{h}{|h|}f\Big)
\end{align}
is subharmonic on $\D$ for every analytic function $f$ on $\mathbb D$.
\end{lem}

\begin{proof}
 Clearly, we  need only to consider the case that  $f\not\equiv0$. We first show that $V_f$ is subharmonic on  $\{z\in \mathbb D: f(z)\neq0\}$. To this end, we
fix $z_0\in\D$ with $f(z_0)\neq 0$
and choose an open disk $U\subset\D$ containing $z_0$ on which $f$
has no zeros. Note that both $h$ and $f$ are harmonic
and nonvanishing on $U$. By
Lemma \ref{argument}, there exist real-valued functions
$\theta_h,\theta_f\in C^\infty(U)$ such that
\begin{align*}
h=|h|e^{\ii\theta_h} \ \ \ \  \mathrm{and}\ \ \ \
f=|f|e^{\ii\theta_f}
\end{align*}
on $U.$ Set $\theta=\theta_h+\theta_f$. Then $\theta\in C^\infty(U)$ and
$$
hf=|h||f|e^{\ii(\theta_h+\theta_f)}=|hf|e^{\ii\theta}.
$$
Consequently, we get that
$$
\mathrm{Re}\Big(\frac{h}{|h|}f\Big)=|f|\cos\theta.
$$

Denote $w(z)=\log|h(z)|$. Then $w(z)\in J$ and  (\ref{V_f})  becomes
\begin{align*}
V_f=p(w)|f|+g(w)\operatorname{Re}\Big(\frac{h}{|h|}f\Big)=|f|\bigl[p(w)+g(w)\cos\theta\bigr].
\end{align*}
Observe that  $g(x)>2$ for $x\in J$ and
\begin{align*}
g'(x)=g(x)[4g(x)-5],\qquad
\frac{p(x)}{g(x)}=\sqrt{1-\frac{1}{g^2(x)}}\in(0,1).
\end{align*}
Let
\begin{align*}
X=\frac{\partial h}{h}+\overline{\bigg[\frac{\overline\partial h}{ h}\bigg]},\qquad
Y=\frac{\partial h}{h}-\overline{\bigg[\frac{\overline\partial h}{ h}\bigg]},\qquad
k=\frac{f'}{f}.
\end{align*}
It follows that
\begin{align*}
\frac{4\partial\overline\partial V_f}{|f|g(w)}
&=\frac{4}{|f|g(w)}\bigg\{
 [p(w)+g(w)\cos\theta]\,\partial\overline\partial(|f|)+|f|\,\partial\overline\partial[p(w)+g(w)\cos\theta]\\
&\ \ \ \ +2\operatorname{Re}\Big[(\partial|f|)
 \big\{[p'(w)+g'(w)\cos\theta]\overline\partial w-g(w)\sin\theta\,\overline\partial\theta\big\}\Big]\bigg\}\\
&=\Lambda|X|^2+\frac{p(w)}{g(w)}|k|^2\notag+\biggl[\frac{g(w)(4g(w)-5)}{p(w)}
 \ \ \ \ +(4g(w)-6)\cos\theta\biggr]|Y|^2\\
& \ \  \ \ +2\operatorname{Re}\bigl[PX\overline k+QY\overline k
 -\ii(4g(w)-6)\sin\theta\,X\overline Y\bigr],
\end{align*}
where
$$
\begin{cases}
\Lambda=(4g(w)-5)(4g(w)-1)\Big(\frac{g(w)}{p(w)}+\cos\theta\Big) +(4g(w)-5)^2\Big(\frac{2g(w)}{p(w)}-\frac{g(w)^3}{p(w)^3}+\cos\theta\Big),\vspace{2mm}\\
P=(4g(w)-5)\Big(\frac{g(w)}{p(w)}+\cos\theta-\ii\sin\theta\Big), \vspace{2mm}\\
Q=-\cos\theta+\ii\sin\theta.
\end{cases}
$$
Multiplying the expression for $\frac{4\partial\overline\partial V_f}{|f|g(w)}$ by $\frac{p(w)}{g(w)}$, we obtain
\begin{align}\label{Vf}
\begin{split}
\frac{4p(w)\,\partial\overline\partial V_f}{|f|g^2(w)}
={}&\frac{p^2(w)}{g^2(w)}|k|^2
 +2\frac{p(w)}{g(w)}\operatorname{Re}\Big[(PX+QY)\overline k\Big]
 +\frac{p(w)}{g(w)}\Lambda|X|^2\\
&+\Big[4g(w)-5+\frac{(4g(w)-6)p(w)}{g(w)}\cos\theta\Big]|Y|^2\\
&-2\operatorname{Re}\Big(\ii\frac{(4g(w)-6)p(w)}{g(w)}
 \sin\theta\,X\overline Y\Big)\\[3pt]
={}&\Big|\frac{p(w)}{g(w)}k+PX+QY\Big|^2+\alpha|X|^2+\beta|Y|^2+2\operatorname{Re}(\gamma X\overline Y)\\
={}&\Big|\frac{p(w)}{g(w)}k+PX+QY\Big|^2+\beta\biggl|Y+\frac{\gamma}{\beta} X\Big|^2
 +\frac{\alpha\beta-|\gamma|^2}{\beta}|X|^2,
 \end{split}
\end{align}
where
\begin{align*}
\begin{cases}
\alpha=(4g(w)-5)(4g(w)-1)\Big(1+\frac{p(w)}{g(w)}\cos\theta\Big)\vspace{2mm}\\
\ \ \ \ \ +(4g(w)-5)^2\Big[1-\frac{2g(w)^2}{p(w)^2}+\Big(\frac{p(w)}{g(w)}-\frac{2g(w)}{p(w)}\Big)\cos\theta\Big],\vspace{2mm}\\
\beta=(4g(w)-6)\Big(1+\frac{p(w)}{g(w)}\cos\theta\Big)>0,\vspace{2mm}\\
\gamma=(4g(w)-5)\Big(1+\frac{g(w)}{p(w)}\cos\theta\Big)\vspace{2mm}\\
\ \ \ \ \ +\ii\Big[\frac{g(w)(4g(w)-5)}{p(w)}-\frac{(4g(w)-6)p(w)}{g(w)}\Big]\sin\theta.
\end{cases}
\end{align*}
Then elementary computation gives
\begin{align*}
\frac{p(w)}{g(w)}\Lambda-|P|^2=\alpha,\qquad 4g(w)-5+\frac{(4g(w)-6)p(w)}{g(w)}\cos\theta-|Q|^2=\beta
\end{align*}
and
\begin{align*}
-\ii\frac{(4g(w)-6)p(w)}{g(w)}\sin\theta-P\overline Q=\gamma.
\end{align*}
Since
\begin{align*}
p^2(w)=g^2(w)-1,
\end{align*}
the above three equalities yield
\begin{align*}
\begin{split}
\alpha\beta-|\gamma|^2
=3(g(w)-2)\bigg[&\frac{(4g(w)-5)(4g^2(w)-9g(w)+6)}
{g^2(w)-1}\times\bigg(1+\frac{p(w)}{g(w)}\cos\theta\bigg)^2\\
&\ \ +\frac{5g(w)-6}{g^2(w)}\sin^2\theta\bigg].
\end{split}
\end{align*}
Recalling  that $g(w)>2$ for each $w\in J$, we have
\begin{align*}
4g^2(w)-9g(w)+6=4[g(w)-2]^2+7[g(w)-2]+4>0.
\end{align*}
It follows that
$\alpha\beta-|\gamma|^2\geqslant 0.$
Therefore, we have by (\ref{Vf})  that
\begin{align*}
\frac{4p(w)\,\partial\overline\partial V_f}{|f|g^2(w)}\geqslant 0 \ \  \mathrm{on} \ \ U.
\end{align*}
By  the arbitrariness of $z_0$, we deduce that $\Delta V_f\geqslant0$ on  $\{z\in \mathbb D: f(z)\neq 0\}$, which implies $V_f$ is subharmonic there.

It remains to show that $V_f$ is subharmonic on a neighborhood of each zero of $f$.
Since the zeros of $f$ are isolated, for each such zero $z_0$,  we can choose $r>0$ such that
\begin{align*}
D_{z_0}=\{z:|z-z_0|<r\}\subset\D \ \ \ \ \mathrm{and}\ \ \ \
f(z)\ne0\quad(z\in D_{z_0}\backslash\{z_0\}).
\end{align*}
From the preceding discussion, $V_f$ is subharmonic on $D_{z_0}\backslash\{z_0\}$.
By the definition of  $V_f$, it  is continuous on $D_{z_0}$ and
\begin{align*}
\lim_{\substack{z\to z_0\\z\ne z_0}}V_f(z)=V_f(z_0)=0.
\end{align*}
In particular, $V_f$ is bounded  near $z_0$.
Since $\{z_0\}$ is a closed polar set, applying Lemma~\ref{polar} with the open disk $D_{z_0}$ and the subharmonic function $V_f\big|_{D_{z_0}\backslash\{z_0\}}$,
we obtain a subharmonic extension $\widecheck{V}_f$ to $D_{z_0}$.
By upper semicontinuity and the submean inequality, we have that
\begin{align*}
\limsup_{\substack{z\to z_0\\z\ne z_0}}V_f(z)&=\limsup_{\substack{z\to z_0\\z\ne z_0}}\widecheck {V}_f(z)
\leqslant \widecheck{V}_f(z_0)\leqslant\frac1{2\pi}\int_0^{2\pi}\widecheck V_f(z_0+te^{\ii\theta})\,d\theta\\
&=\frac1{2\pi}\int_0^{2\pi}V_f(z_0+te^{\ii\theta})\,d\theta
\end{align*}
for $t\in (0, r)$. This
 implies $\widecheck {V}_f(z_0)=0=V_f(z_0)$, since
$$\lim_{t\to 0}\frac1{2\pi}\int_0^{2\pi}V_f(z_0+te^{\ii\theta})\,d\theta=0$$
and $\limsup\limits_{\substack{z\to z_0\\z\ne z_0}}V_f(z)=0.$
It follows that $V_f$ is subharmonic
on $D_{z_0}$.
Since $z_0$ is arbitrary, we conclude that $V_f$ is subharmonic on $\D$, finishing the proof.
\end{proof}

Now we are ready to  present the proof of Theorem \ref{main5}.

\begin{proof}[Proof of Theorem \ref{main5}]
It is sufficient to show that  $\T_\varphi$ is bounded below on the Hardy space $H^2$. Furthermore, we may assume that $\|\varphi\|_{L^\infty(\partial\D)}=1$. Hence, $|\varphi(\zeta)|\leqslant 1$ for a.e. $\zeta\in\partial\D$.

Let
\begin{align*}
\delta=\inf_{z\in\D}|\widehat{\varphi}(z)|>\frac56,\qquad
d=\Bigl(\frac38\Bigr)^{\frac15}.
\end{align*}
Then we have
\begin{align*}
\delta\leqslant|\widehat{\varphi}(z)|\leqslant\widehat{|\varphi|}(z)\leqslant1,
\qquad z\in\D,
\end{align*}
which gives
\begin{align}\label{boundary}
\delta\leqslant|\varphi(\zeta)|=\lim_{r\to1}|\widehat{\varphi}(r\zeta)|\leqslant1
\end{align}
for a.e. $\zeta\in\partial\D.$
Since
\begin{align*}
\Bigl(\frac{5}{6}\Bigr)^5-\frac{3}{8}>0,
\end{align*}
we can choose $R$ such that
$
1<R<\frac\delta d$
and thus
$$Rd<\delta\leqslant|\widehat{\varphi}(z)|\leqslant1<R, \ \ \ \ z\in \mathbb D.$$
Let $g$ and $p$ be the functions defined in Lemma \ref{subharmonic}.
Then $[\log\delta,0]\subset(\log(Rd),\log R)$ and
\begin{align*}
g'(x)=g(x)[4g(x)-5]>0,\qquad x\in[\log\delta,0].
\end{align*}
Since $g$ is positive and increasing on this interval,
\eqref{boundary} gives
\begin{align}\label{g(log)}
0<g(\log\delta)\leqslant g(\log|\varphi|)\leqslant g(0)
\end{align}
 for a.e.   $\zeta\in\partial\D$.
Define the boundary function
\begin{align*}
\psi=g(\log|\varphi|)\frac{\varphi}{|\varphi|}.
\end{align*}
Then $\psi\in L^\infty(\partial\D)$, since
\begin{align*}
|\psi|=g(\log|\varphi|)\leqslant g(0)
\qquad\text{a.e. on }\partial\D.
\end{align*}

Let $f$ and $f_0$ be analytic polynomials with $f_0(0)=0$.
For every $\lambda\in\mathbb C$ with $|\lambda|=1,$ applying Lemma~\ref{subharmonic} with the analytic polynomial $\lambda ff_0$ shows that
$$V_{\lambda ff_0}=p(\log|\widehat{\varphi}|)|\lambda f f_0|
 +g(\log|\widehat{\varphi}|)\operatorname{Re}\Big(\frac{\widehat{\varphi}}{|\widehat{\varphi}|}\lambda f f_0\Big)$$ is subharmonic on $\D$.
Since $f_0(0)=0$, we have $V_{\lambda ff_0}(0)=0$.
For every $0<r<1$, the submean inequality on the circle $\{z\in \mathbb C:|z|=r\}$ now gives
\begin{align*}
0=V_{\lambda ff_0}(0)
\leqslant\int_{\partial\D}V_{\lambda ff_0}(r\zeta)\,dm(\zeta).
\end{align*}
Since $g$ and $p$ are  both increasing on $[\log\delta,0]$, we have
\begin{align*}
|V_{\lambda ff_0}(r\zeta)|
&\leqslant\bigl[p(\log|\widehat{\varphi}(r\zeta)|)+g(\log|\widehat{\varphi}(r\zeta)|)\bigr]|f(r\zeta)f_0(r\zeta)|\\
&\leqslant \bigl[p(0)+g(0)\bigr]|f(r\zeta)f_0(r\zeta)|\\
&\leqslant \bigl[p(0)+g(0)\bigr]\|ff_0\|_{L^\infty(\mathbb D)},
\end{align*}
where the second inequality follows from
$\log \delta\leqslant \log |\widehat{\varphi}(r\zeta)|\leqslant 0.$
Thus, the dominated convergence theorem yields
\begin{align}\label{eq:DCT}
\begin{split}
0&\leqslant \lim_{r\to 1^-}\int_{\partial\D}
V_{\lambda ff_0}(r\zeta)\,dm(\zeta)=\int_{\partial\D}
\lim_{r\to 1^-}V_{\lambda ff_0}(r\zeta)\,dm(\zeta)\\
&=\int_{\partial\D}[p(\log|\varphi|)|ff_0|](\zeta)\,dm(\zeta)
+\operatorname{Re}\Big(
\lambda\int_{\partial\D}(\psi ff_0)(\zeta)\,dm(\zeta)
\Big)
\end{split}
\end{align}
for every $|\lambda|=1$.

If $\int_{\partial\D}(\psi ff_0)(\zeta)\,dm(\zeta)\neq 0$,
let $\theta$ be its argument and choose $\lambda=-e^{-\ii\theta}$.
Then $|\lambda|=1$ and
\begin{align*}
\operatorname{Re}\Big(\lambda\int_{\partial\D}(\psi ff_0)(\zeta)\,dm(\zeta)\Big)
=-\Big|\int_{\partial\D}(\psi ff_0)(\zeta)\,dm(\zeta)\Big|.
\end{align*}
If  $\int_{\partial\D}(\psi ff_0)(\zeta)\,dm(\zeta)=0$, the same equality holds with $\lambda=1$.
Substituting this choice of $\lambda$ into \eqref{eq:DCT}, we have
\begin{align*}
\Big|\int_{\partial\D}(\psi ff_0)(\zeta)\,dm(\zeta)\Big|
\leqslant\int_{\partial\D}[p(\log|\varphi|)|ff_0|](\zeta)\,dm(\zeta).
\end{align*}
Since $p^2=g^2-1$, we have by (\ref{g(log)}) that
\begin{align*}
\frac{p(\log|\varphi(\zeta)|)}{g(\log|\varphi(\zeta)|)}
=\sqrt{1-\frac1{g^2(\log|\varphi(\zeta)|)}}\leqslant\sqrt{1-\frac1{g^2(0)}}
=\frac{p(0)}{g(0)}<1
\end{align*}
for a.e. $\zeta\in\partial\D$. Consequently,
\begin{align*}
p(\log|\varphi(\zeta)|)
\leqslant\frac{p(0)}{g(0)}g(\log|\varphi(\zeta)|).
\end{align*}
It follows that
\begin{align}\label{pairing}
\begin{split}
\Biggl|\int_{\partial\D}(\psi ff_0)(\zeta)\,dm(\zeta)\Biggr|
&\leqslant\int_{\partial\D}[p(\log|\varphi|)|ff_0|](\zeta)\,dm(\zeta)\\
&\leqslant\frac{p(0)}{g(0)}
\int_{\partial\D}[g(\log|\varphi|)|ff_0|](\zeta)\,dm(\zeta)\\
&\leqslant\frac{p(0)}{g(0)}\bigg(\int_{\partial\D}[g(\log|\varphi|)|f|^2](\zeta)\,dm(\zeta)\bigg)^{\frac{1}{2}}\\
&\ \ \ \ \times
\bigg(\int_{\partial\D}[g(\log|\varphi|)|f_0|^2](\zeta)\,dm(\zeta)\bigg)^{\frac{1}{2}}.
\end{split}
\end{align}
Since $\psi$ and $g(\log|\varphi|)$ are bounded, both sides of (\ref{pairing}) are continuous in  $f$ and $f_0$ with respect to the $H^2$-norm. Moreover, since analytic polynomials are dense in $H^2$ and those vanishing at the origin are dense in
$H_0^2$,  the estimate in  (\ref{pairing}) can be extended to all $f\in H^2$ and $f_0\in H_0^2$.

By (\ref{g(log)}),  $g(\log|\varphi|)$ and $\sqrt{g(\log|\varphi|)}$ both belong to $L^2(\partial \mathbb D)$, and $g(\log|\varphi|)$ is bounded below by a positive constant. Hence, by \cite[Corollary 6.25]{Douglas}, there exists an outer function $f_1$ such that
$$|f_1(\zeta)|^2=g(\log|\varphi(\zeta)|)$$
for a.e. $\zeta\in\partial\D$. Using \eqref{g(log)} again, we have
\begin{align*}
0<g(\log\delta)\leqslant |f_1(z)|^2\leqslant g(0),\qquad z\in\D,
\end{align*}
which gives  that  $f_1$ and $\frac{1}{f_1}$ are both in $H^\infty$.
With this choice of $f_1$, we define $\sigma=\frac\psi{f_1^2}.$
Then  $|\sigma|=\frac{g(\log|\varphi|)}{|f_1|^2}=1$ a.e. on $\partial \D$.

Now we are going to
show that the Toeplitz operator $\mathbb T_{\sigma}$ is bounded below on $H^2$.
For $f\in H^2$ and $f_0\in H_0^2$, we have
$$
\frac f{f_1}\in H^2,\qquad
\frac{f_0}{f_1}\in H_0^2,$$
and
$$
\begin{cases}
\int_{\partial\D}g(\log|\varphi|)(\zeta)\Big|\frac f{f_1}(\zeta)\Big|^2\,dm(\zeta)
=\|f\|_2^2,\vspace{2mm}\\
\int_{\partial\D}g(\log|\varphi|)(\zeta)\Big|\frac {f_0}{f_1}(\zeta)\Big|^2\,dm(\zeta)=\|f_0\|_2^2.
\end{cases}$$
Applying (\ref{pairing}) to $\frac f{f_1}$ and $\frac{f_0}{f_1}$, we conclude that
\begin{align*}
\bigg|\int_{\partial\D}(\sigma ff_0)(\zeta)\,dm(\zeta)\bigg|=\bigg|\int_{\partial\D}\bigg(\psi\frac f{f_1}\frac{f_0}{f_1}\bigg)(\zeta)\,dm(\zeta)\bigg|\leqslant \frac{p(0)}{g(0)}\|f\|_2\|f_0\|_2.
\end{align*}
Recalling that $(H^2)^\perp=\{\overline{f_0}: f_0\in H_0^2\}$, we have
\begin{align*}
\|\HH_{\sigma}f\|_2=\sup_{\substack{f_0\in H_0^2\\\|f_0\|_2=1}}
\Big|\int_{\partial\D}(\sigma ff_0)(\zeta)\,dm(\zeta)\Big|\leqslant \frac{p(0)}{g(0)}\|f\|_2, \ \ \ \  f\in H^2.
\end{align*}
This gives
\begin{align}\label{sigma}
\|\T_{\sigma}f\|_2^2=\|\sigma f\|_2^2-\|\HH_{\sigma}f\|_2^2\geqslant\biggl(1-\frac{p^2(0)}{g^2(0)}\biggr)\|f\|_2^2=\frac{\|f\|_2^2}{g^2(0)},
\end{align}
where the last equality follows from  $p^2(0)=g^2(0)-1$.

To complete the proof, it is sufficient  to show that $\mathbb T_\varphi$ is bounded below on $H^2$.
Since $\delta\leqslant|\varphi|\leqslant1$ a.e. on $\partial \mathbb D$, we have
\begin{align*}
0<g(\log\delta)\leqslant\frac{g(\log|\varphi|)}{|\varphi|}
\leqslant\frac{g(0)}{\delta} \ \ \ \text{a.e. \  on}\  \partial\D.
\end{align*}
 Thus,  we may choose an outer function $f_2$ such that
\begin{align*}
|f_2|^2=\frac{g(\log|\varphi|)}{|\varphi|} \ \ \ \text{a.e. \  on}\  \partial\D.
\end{align*}
 It follows that
$|f_2|^2\varphi=\psi$ a.e. on $\partial\mathbb D$. Moreover,
\begin{align*}
0<g(\log\delta)\leqslant|f_2(z)|^2\leqslant\frac{g(0)}{\delta}, \qquad z\in\D.
\end{align*}
Hence
\begin{align*}
f_2,\frac{1}{f_2}\in H^\infty,\qquad
\|f_2\|_\infty^2\leqslant\frac{g(0)}{\delta}.
\end{align*}
Therefore,
\begin{align*}
\T_{\sigma}\T_{\frac{f_1^2}{f_2}}f
&=\mathbb P\biggl(\frac{\psi}{f_2}f\biggr)
=\mathbb P(\overline{f}_2\varphi f)=\T_{\overline{f}_2\varphi}f, \ \ \ \ f\in H^2,
\end{align*}
which implies that
\begin{align}\label{TT}
\T_{\overline{f}_2}\T_\varphi
&=(\T_{\overline\varphi}\T_{f_2})^*
=(\T_{\overline\varphi f_2})^*
=\T_{\overline{f}_2\varphi}
=\T_{\sigma}\T_{\frac{f_1^2}{f_2}}.
\end{align}
Note that
\begin{align*}
\biggl|\frac{f_1^2}{f_2}\biggr|^2
=\frac{g(\log|\varphi|)^2}{\frac{g(\log|\varphi|)}{|\varphi|}}
=g(\log|\varphi|)|\varphi|
\geqslant\delta g(\log\delta) \ \ \ \text{a.e. \  on}\  \partial\D.
\end{align*}
Combining this with \eqref{sigma} and (\ref{TT}), we derive  that
\begin{align*}
\|\T_\varphi f\|_2
&\geqslant\frac{\|\T_{\overline{f}_2}\T_\varphi f\|_2}{\|f_2\|_\infty}
=\frac{\big\|\T_{\sigma}\big(\frac{f_1^2}{f_2}f\big)\big\|_2}{\|f_2\|_\infty}
\geqslant\frac{\big\|\frac{f_1^2}{f_2}f\big\|_2}{g(0)\|f_2\|_\infty}
\geqslant\frac{\delta\sqrt{g(\log\delta)}}{g(0)^{\frac{3}{2}}}\|f\|_2
\end{align*}
for all $f\in H^2$.  This means that $\mathbb T_{\varphi}$ is bounded below on the Hardy space $H^2$, as required. Thus the proof of Theorem \ref{main5} is finished.
\end{proof}

\subsection{A new counterexample to the Douglas question on the Hardy space}\mbox{}

Inspired by the counterexample to the Douglas question on the Bergman space constructed in
Section \ref{S4} (Theorem \ref{M0}), we can adapt the ideas therein to construct a new counterexample to the Douglas question on the Hardy space. In fact, unlike Wolff's counterexample, which is the  limit of a sequence of martingales, our counterexample admits an explicit expression.

\begin{thm}\label{MH}
There exists a function $\varphi\in L^\infty(\partial\D)$ such that $|\widehat\varphi(z)|\geqslant \frac{1}{16}$ for all $z\in\D$, but $\T_\varphi$ is not invertible  on the Hardy space $H^2$.
\end{thm}

\begin{proof}
To explain how to construct such a function $\varphi$, we divide the proof into four steps.

\textbf{Step 1.} \emph{We first construct a (nonzero) real-valued function $\sigma$ such that $\T_\sigma$ is not bounded below on $H^2$ and $\widehat\sigma$ vanishes on the real diameter.}

Let $E=\{\zeta\in\partial\D:\im(\zeta)<0\}$ and  $\chi_E$ be its characteristic function. Define
$$
 \sigma=2\chi_E-1.
$$
Thus $\sigma$ is $1$ on the lower semicircle and $-1$ on the upper semicircle. Since $\sigma(\overline\zeta)=-\sigma(\zeta)$ when $\zeta\in \partial\mathbb D\backslash\{\pm 1\}$,  we have that $\widehat{\sigma}(x)=0$ for $x\in(-1, 1)$.

To show that $\T_\sigma$ is not bounded below, we need to construct a family of nonzero functions $f\in H^2$ such that $\sigma f$ is close to $-\ii\overline{\zeta f}$, whose projection onto $H^2$ is zero. For $\zeta\ne\pm1$ on $\partial\D$, let $\theta=\arg(1-\zeta^2)$, where $|\theta|<\frac{\pi}{2}$. Since $1-\zeta^2=-2\ii\zeta\im(\zeta)$, we have
$$\sigma e^{-\mathrm{i}\theta} = \sigma \frac{|1-\zeta^2|}{1-\zeta^2} = \sigma \frac{2|\operatorname{Im}(\zeta)|}{-2\mathrm{i}\zeta\operatorname{Im}(\zeta)} =(-\mathrm{i}\overline{\zeta})\sigma^2=-\mathrm{i}\overline{\zeta}.$$
For $0<\varepsilon<1$, we define
$$
 f_\varepsilon(z)=(1-z^2)^{-\frac{1-\varepsilon}{2}},\qquad z\in\D.
$$
We claim that $f_{\varepsilon}$ is the desired function in $H^2$. Indeed,
since $\frac{1}{2}\leqslant r<1$,
$$
 |1-r^2\zeta^2|^2=(1-r^2)^2+r^2|1-\zeta^2|^2\geqslant\tfrac14|1-\zeta^2|^2.
$$
As $|1-\zeta^2|^{\varepsilon-1}$ is integrable, we have by the dominated convergence theorem that $f_\varepsilon(r\zeta)\to f_\varepsilon(\zeta)$ in $L^2(\partial\mathbb D)$ as $r\rightarrow 1^-$. This gives that $f_\varepsilon\in H^2$. Moreover, observe  that
$$
 (\sigma f_\varepsilon)(\zeta)=\sigma(\zeta) e^{-\ii(1-\varepsilon)\theta(\zeta)}\overline{f_\varepsilon(\zeta)}
 =-\ii\overline{\zeta f_\varepsilon(\zeta)}\,e^{\ii\varepsilon\theta(
 \zeta)}
$$
and $\overline{\zeta f_\varepsilon}\in (H^2)^{\bot}$. Then using $|e^{\ii\varepsilon\theta}-1|\leqslant\varepsilon|\theta|$ gives
\begin{align}\label{Tsigma}
 \|\T_\sigma f_\varepsilon\|_2
 \leqslant\|\sigma f_\varepsilon+\ii\overline\zeta\,\overline{f_\varepsilon}\|_2
 \leqslant \frac{\pi\varepsilon}{2}\|f_\varepsilon\|_2.
\end{align}
Since $f_\varepsilon(0)=1$, letting $\varepsilon\to0^+$ proves the assertion.

\textbf{Step 2.} \emph{We modify $\sigma$ so that $\widehat{\sigma}$ acquires a nonzero imaginary part near the real diameter. To preserve the conclusion of Step 1, we multiply $\sigma$ by an analytic factor and the conjugate of an analytic factor.}

Since $\chi_E=\frac{1+\sigma}{2}$, we have $\widehat{\chi_E}=\frac{1+\widehat{\sigma}}{2}$.  Thus, it is natural to consider adding the term $\mathrm{i}\chi_E$ to $\sigma$: $$\T_{\sigma+\ii\chi_E}=\Big(1+\frac{\ii}{2}\Big)\T_\sigma+\frac{\ii}{2}I,$$ where $I$ is the identity on $H^2$. However, $\T_{\sigma+\ii\chi_E}$ is invertible on $H^2$. Therefore, further modification is required.

On the other hand, if $F,G,\frac{1}{F},\frac{1}{G}$ are  in $H^\infty$, then
$\T_{\overline G\sigma F}=\T_{\overline G}\T_\sigma\T_F$.
Therefore, we  seek a product $\overline G\sigma F$ containing a term close to $\ii\chi_E$.
If $p$ is analytic with $|p|=1$ on $E$ and $|p|$ small on the other semicircle, the product $\overline p\sigma(\ii p)=\ii\sigma|p|^2$ has precisely this property. Now we are going to construct $p$.

For $z\in\D$, let $w=\frac{1+z}{1-z}$. Since
$$
 \re (w)=\frac{1-|z|^2}{|1-z|^2}>0,\qquad
 \frac{1+e^{\ii t}}{1-e^{\ii t}}=\ii\cot\Big(\frac {t}{2}\Big),\quad 0<|t|<\pi,
$$
the bounded harmonic function $-\frac{2}{\pi}\arg (w)$ has boundary values $\sigma$ and
$$
 \widehat{\sigma}(z)=-\frac {2}{\pi}\arg\Big(\frac{1+z}{1-z}\Big), \ \ \ \  z\in \mathbb D.
$$
To construct the desired analytic function, we consider the function $p$ defined in (\ref{p}):
\begin{align*}
 p(z)=\exp\bigg\{-3\pi+6\ii\Log\Big(\frac{1+z}{1-z}\Big)\bigg\},\qquad z\in\D.
\end{align*}
Then $p$ is analytic and has no zeros on $\D$. Recall from the proof of Lemma \ref{4.1.2} that $$e^{-6\pi}=\rho<|p(z)|=e^{-3\pi+3\pi\widehat{\sigma}(z)}<1$$ for $z\in \mathbb{D}$.  Moreover, note that
\begin{align}\label{|p|}
 |p(\zeta)|=\begin{cases}1,&\zeta\in E,\\ \rho,&\zeta\in\partial\D\backslash E.\end{cases}
\end{align}
In particular, $\|\sigma|p|^2-\chi_E\|_\infty=\rho^2$. Taking $F=C+\ii p$ and $G=C+p$ with $C$ a positive constant, we obtain
$$
 \overline G\sigma F=C^2\sigma+\ii\sigma|p|^2+C\sigma(\ii p+\overline p).
$$

\textbf{Step 3.} \emph{In this step, we construct the symbol $\varphi$ and show that $\T_\varphi$ is not bounded below on $H^2$.}

Define three functions as follows:
\begin{align}\label{phiFG}
 F=5+\ii p,\qquad G=5+p,\qquad
 \varphi= \overline{G}\sigma F.
\end{align}
By (\ref{|p|}), both $|F|$ and $|G|$ lie between $4$ and $6$ on $\D$. In particular, $\varphi\in L^\infty(\partial\D)$,  $\frac{1}{F}\in H^\infty$ and $\frac{1}{G}\in H^\infty$. For $0<\varepsilon<1$, let $g_\varepsilon=\frac{f_\varepsilon}{F}$. Then $g_\varepsilon\in H^2$, $g_\varepsilon\ne0$ and $\|f_\varepsilon\|_2\leqslant6\|g_\varepsilon\|_2$. Then it follows from (\ref{Tsigma}) that
\begin{align*}
 \|\T_{\varphi} g_\varepsilon\|_2= \|\T_{\overline{G}} \T_{\sigma}\T_{F} g_\varepsilon\|_2
 =\|\T_{\overline G}\T_\sigma f_\varepsilon\|_2
 \leqslant 6\|\T_\sigma f_\varepsilon\|_2
 \leqslant 3\pi\varepsilon\|f_\varepsilon\|_2
 \leqslant 18\pi\varepsilon\|g_\varepsilon\|_2.
\end{align*}
Setting $h_\varepsilon=\frac{g_\varepsilon}{\|g_\varepsilon\|_2}$, we have $\|h_\varepsilon\|_2=1$ and $\|\T_\varphi h_\varepsilon\|_2\to0$ as $\varepsilon\to0^+$. This implies that $\T_\varphi$ is not bounded below on $H^2$.

\textbf{Step 4.} \emph{In the final step, we prove that the modulus of the harmonic extension of $\varphi$ is bounded below by some positive constant on $\D$.}

From (\ref{phiFG}), we can write $\varphi$ as
\[
 \varphi=25\sigma+\ii\sigma|p|^2+5(\ii\sigma p+\sigma\overline p).
\]
By (\ref{|p|}), $\sigma|p|^2=\chi_E-\rho^2(1-\chi_E)$. Define $q=\widehat{\sigma p}$. Then we have $\widehat{\sigma\overline p}=\overline q$. Consequently,
\begin{equation}\label{phihat}
 \widehat\varphi=25\widehat{\sigma}+\ii\bigg(\frac{1+\widehat{\sigma}}{2}-\rho^2\frac{1-\widehat{\sigma}}{2}\bigg)
                  +5(\ii q+\overline q).
\end{equation}

On the real diameter of $\mathbb D$,  $\frac{1+\widehat{\sigma}}{2}-\rho^2(\frac{1-\widehat{\sigma}}{2})=\frac{1-\rho^2}{2}$. In addition,  we also have
$$
 |q|\leqslant \|\sigma p\|_\infty \leqslant 1,\qquad
 |q-p|=\big|\widehat{(\sigma-1)p}\big|\leqslant 2\rho,
$$
since  $(\sigma-1)p=0$ on $E$ and  $|(\sigma-1)p|=2\rho$ on the upper semicircle.
If $|\widehat{\sigma}|\geqslant \frac{1}{2}$, taking real parts in (\ref{phihat}) gives
\[
 |\widehat\varphi|\geqslant|\re(\widehat\varphi)|
 \geqslant25|\widehat{\sigma}|-10|q|\geqslant\frac{25}{2}-10=\frac{5}{2}.
\]
If $|\widehat{\sigma}|<\frac{1}{2}$, then $|q|\leqslant |p|+2\rho\leqslant e^{-3\pi/2}+2\rho$. Now taking imaginary parts in (\ref{phihat}) and using $e^{-\frac{3\pi}{2}}<\frac{1}{64}$ and $\rho<\frac{1}{1000}$, we get that
\begin{align*}
 \im(\widehat\varphi)
 \geqslant\frac{1+\widehat{\sigma}}{2}-\rho^2\frac{1-\widehat{\sigma}}{2}-10|q|
 \geqslant\frac{1}{4}-\rho^2-10(e^{-\frac{3\pi}{2}}+2\rho)>\frac{1}{16}.
\end{align*}
From the above arguments, we conclude that $|\widehat\varphi(z)|\geqslant\frac{1}{16}$ for all $z\in \mathbb D$. This completes the proof of Theorem \ref{MH}.
\end{proof}

\subsection*{AI Declaration}
The third author (Xianfeng Zhao) of this paper has been studying the Douglas question on the Bergman space since 2012, and has successively considered non-negative symbols, radial symbols, harmonic polynomial symbols, and general harmonic symbols. In recent years, he has investigated the class of harmonic functions of the form
$$
\big\{\overline{z}^2+a\overline{z}+b+p(z): a, b\in \mathbb{C},\ p \text{ is an analytic polynomial}\big\},
$$
and has attempted to construct a counterexample to the Douglas question by solving
second-order differential equations with analytic coefficients. However, these attempts were unsuccessful. Recently, the three authors of this paper, with the assistance of GPT-6.3 Astra, constructed a bounded harmonic function and provided a negative answer to the Douglas question on the Bergman space.

Based on our previous research experience, solving the integral equation $P(hf)=0$ (where $h$ is a bounded harmonic function) in the Bergman space of the open unit disk $\mathbb{D}$ is a challenging problem. On the other hand, inspired by the work of Douglas and Kim \cite{DK} about multiplication operators on an annulus, we asked ChatGPT in December 2026 to first consider the corresponding problem on some annulus, and then to attempt to pull the symbol back to $\mathbb D$ via a holomorphic covering map. This time, it finally found a counterexample! However, it was a very complicated harmonic function involving, in addition to logarithmic functions, hyperbolic sine and hyperbolic cosine functions, and the reasoning and argumentation process relied heavily on numerical computations. Subsequently, the authors continued the discussion with ChatGPT, guiding it to construct a counterexample using a certain composition or combination of radial functions and rational functions. After multiple rounds of discussion and analysis, an example that we desired was eventually successfully constructed. After carefully reviewing and analyzing the counterexample constructed by ChatGPT, we sorted out the proof details of this example, supplemented and refined some of the reasoning details based on the authors' own understanding, and rewrote the entire proof process, thereby making it more well-structured and more accessible to readers.

As mentioned in the previous paragraph, inspired by \cite{DK}, an attempt was made to first construct a Toeplitz operator on the Bergman space of an annulus $\Omega$ such that its symbol $H$ is harmonic and bounded below on $\Omega$, while the corresponding Toeplitz operator has a nontrivial kernel, and then to obtain a harmonic function $h$ satisfying the required conditions on the unit disk by means of some holomorphic
covering map. This idea is original to the three authors. To make the construction process in Section \ref{S4} clear, we divide the original construction details provided by AI into several  lemmas. In Lemma \ref{4.1.1}, the construction of the harmonic function $H$ on $\Omega$ was given by AI, and on the basis of our understanding, we organized and supplemented the proof details. The  harmonic function $h$ (defined on $\mathbb D$) was written down by the three authors (in fact, this  is straightforward). In the proof of Lemma \ref{4.1.2}, the verification that $|h|$ is bounded below on $\mathbb D$ was mainly completed by the three authors. Finally, the approach for proving that the Toeplitz operator $T_h$ is not invertible on the Bergman space $L_a^2$ (that is, proving that $T_h$ is not bounded below on $L_a^2$) was proposed by the three authors after discussion, the specific verification details were provided by AI, and after being understood by the authors, the argument was reorganized and clarified.

Except for Section \ref{S4} of this manuscript, no AI tools were used to assist with the mathematical reasoning in the remaining parts.

\subsection*{Acknowledgment}
We are grateful to Professor Dechao Zheng for many helpful discussions and for his useful suggestions. This work was supported by the National Natural Science Foundation of China
(No. 12371125), the Fundamental Research Funds for the Central Universities (2025CDJ-IAISYB-012) and the Inner Mongolia Autonomous Region Science and Technology Program Project (Nos. 2025KYPT0098 and 2026KYPT0006).

\end{document}